\documentclass[11pt,a4paper,reqno]{amsart}

\usepackage[T1]{fontenc}
\usepackage{lmodern}
\numberwithin{equation}{section}
\usepackage{amsmath,amssymb,mathrsfs}
\usepackage[margin=30mm,top=29mm,bottom=28mm,headsep=13pt]{geometry}
\usepackage{microtype}
\usepackage{xcolor}
\definecolor{linkblue}{RGB}{13,74,100}
\usepackage[unicode,colorlinks=true,linkcolor=linkblue,
            citecolor=linkblue,urlcolor=linkblue,bookmarksnumbered=true]{hyperref}

\theoremstyle{plain}
\newtheorem{theorem}{Theorem}[section]
\newtheorem{proposition}[theorem]{Proposition}
\newtheorem{lemma}[theorem]{Lemma}

\theoremstyle{definition}

\newcommand{\C}{\mathbb C}
\newcommand{\R}{\mathbb R}
\newcommand{\D}{\mathbb D}
\newcommand{\B}{\mathbb B}
\newcommand{\E}{\mathcal E}
\newcommand{\K}{\mathcal K}

\newcommand{\dbar}{\bar\partial}
\newcommand{\Real}{\operatorname{Re}}

\newcommand{\eps}{\varepsilon}
\newcommand{\norm}[1]{\lVert#1\rVert}
\DeclareMathOperator{\dist}{dist}

\DeclareMathOperator{\ord}{ord}
\DeclareMathOperator{\id}{id}

\title{Uniform squeezing for smoothly bounded pseudoconvex domains of finite type in $\C^2$}
\date{}
\author{Xingsi Pu\textsuperscript{1} $\&$ Lang Wang\textsuperscript{2} }
\address{$1.$ Mathematical Science Research Center, Chongqing University of Technology, Chongqing, 400054, China}
\address{$2.$ School of Mathematical Sciences, Guizhou Normal University, Guiyang, 550025, P.R. China.}
\email{puxs@cqut.edu.cn,\:wanglang2020@amss.ac.cn}

\subjclass[2020]{32T25, 32H02}

\keywords{Squeezing function, Pseudoconvex domain, Finite D'Angelo type}

\begin{document}

\begin{abstract}
In this paper, we prove that a two dimensional smoothly bounded pseudoconvex domain of finite type is uniformly squeezing. We first prove
an embedding statement for a class of sequences of domains by induction on the lowest nonzero degree of the limiting tangential
polynomial. We then apply this statement to a sequence obtained by
normalizing a fixed domain at moving boundary points.
\end{abstract}

\maketitle
\section{Introduction}
Let \(B_r=B(0,r)\) for the Euclidean ball with radius $r$ centered at 0 in \(\C^n\) and \(\B=B_1\). For a bounded domain $D\subset\C^n$, following \cite{sque},
the squeezing function at \(q\in D\)  is
\[
  s_D(q)=\sup\{r>0:B_r\subset f(D)\subset\B,\ f(q)=0,\
                        f\text{ holomorphic and injective}\}.
\]
 The squeezing function is an important invariant to characterize the geometry of a bounded domain. A bounded domain $D$ is said to be $uniformly\ squeezing$ if there exists some $c>0$ such that $s_D(z)\geq c$ for any $z\in D$. If $s_{D}$ has a positive lower bound, it guaranties the equivalence of the Kobayashi metric, the Carath$\acute{\operatorname{e}}$odory metric and the Bergman metric. One can refer to \cite{sque,yeung} for more details. 

It is well known that bounded strongly pseudoconvex domains with $C^2$ smooth boundary are uniformly squeezing \cite[Theorem 1.3]{sque}, and the main theorem of \cite{kz} implies that bounded convex domains are also uniformly squeezing. For more general domains, the authors of \cite{df} constructed a smoothly bounded pseudoconvex domainthat fails to be uniformly squeezing near an infinite type boundary point. This raises the natural question of whether all bounded finite type domains are uniformly squeezing. In \cite{fr}, by considering the Kobayashi indicatrix, the authors built bounded finite type pseudoconvex domains in $\mathbb{C}^3$ that are not uniformly squeezing. For smoothly bounded pseudoconvex domains in $\C^2$, the authors proved that the Kohn--Nirenberg domain is uniformly squeezing in \cite{FRW}. However, whether an arbitrary smoothly bounded pseudoconvex domain of finite type in $\C^2$ is uniformly squeezing is still unknown.

 For a bounded domain $\Omega$ in $\C^n$, if it is uniformly squeezing, then the quotients of the Bergman metric, Kobayashi metric and Carath$\acute{\operatorname{e}}$odory metric are uniformly bounded on $\Omega$ from \cite[Theorem 3.2]{sque} or \cite[Theorem 2]{yeung}. Moreover, the Bergman metric has bounded quasi-bounded geometry. Sine \cite[Theorem 1]{Catlin2} and  \cite[Proposition 3.10]{lpw}, a two dimensional pseudoconvex finite type domain may be uniformly squeezing. By proving a holomorphic embedding statement with  induction, we prove the following main theorem.
\begin{theorem}\label{thm:main}
Let \(D\subset\subset\C^2\) be a smoothly bounded pseudoconvex domain of finite type. There exists \(c_D>0\) such that
\(s_D(q)\ge c_D\) for all \(q\in D\).
\end{theorem}

This paper is organized as follows. We recall some preliminaries and induction data in Section \ref{sec:induction}. In Section \ref{sec:sector}, we construct a holomorphic coordinate on a cone. We then prove that the rescaled domains satisfy the required neighborhood condition and establish uniform estimates for the $\bar{\partial}$-equation in Section \ref{sec:outer}. Finally, we complete our induction and prove Theorem \ref{thm:main} in Section \ref{sec:glue}.

\section{A finite descent in the tangential degree}\label{sec:induction}

\subsection{Notation}\hfill
\begin{enumerate}
    \item $|\cdot|$ is the standard Euclidean norm in $\C^n$.

    \item $B_r(z)$ denotes the ball with center $z$ and radius $r$.

    \item For a bounded domain $\Omega$, $\operatorname{dist}(x,\Omega)=\inf\{|x-z|:z\in\Omega\}$.
\end{enumerate}

\subsection{Induction data}\label{sec:classes}

Let \(\Omega\subset\C^n\) be an open set, and put
\[
 U_\nu(\Omega)=\{x:\dist(x,\Omega)<\nu\}.
\]
From now on, let \(\{\Omega_j\}\) be a sequence of bounded pseudoconvex domains in $\C^2$ such that \(0\in\partial\Omega_j\) and
\(x_j=(0,-t_j)\in\Omega_j\), where \(t_j>0\) tends to zero. Their
diameters need not be uniformly bounded.

We now introduce a class of bounded pseudoconvex domains that satisfy the above conditions. Fix an even integer \(d\ge2\). Let \(B_{r_{\rm loc}}\) be a fixed ball
about the origin. Assume that for a sequence $\{\Omega_j\}$, there are smooth defining functions \(\rho_j\) which satisfy $\Omega_j\cap B_{r_{loc}}=\{\rho_j<0\}\cap B_{r_{loc}}$ and converge smoothly on compact subsets. Moreover, we assume their expansions have
the form
\begin{equation}\label{eq:jets}
  \rho_j(z,w)=\Real w+\sum_{\ell=2}^d P_{\ell,j}(z)
                 +O\bigl(|z|^{d+1}+|z||w|+|w|^2\bigr)
\end{equation}
on $B_{r_{loc}}$.
Here \(P_{\ell,j}\) is the real homogeneous part of degree \(\ell\)
in \(z,\bar z\) of \(\rho_j(z,0)\) with no pure terms
\(z^\ell,\bar z^\ell\), and the remainder is uniform after shrinking the
ball. Furthermore, \(P_{\ell,j}\to0\) for \(\ell<d\) and
\(P_{d,j}\to P\) in coefficient norm, where \(P\) is subharmonic and nonharmonic. We then introduce the following class of such $\{\Omega_j\}$.

\subsubsection*{The outer neighborhood condition.}
 For each
\(\eta>0\), there exist \(\nu>0\) and an integer $J$ such that: for each $j\geq J$, there exists a bounded pseudoconvex
domain \(V_j\) such that
\begin{equation}\label{eq:tube}
 U_\nu(\Omega_j)\subset V_j,\qquad
 V_j\cap B_{r_{loc}}\subset\{\rho_j<\eta\}.
\end{equation}
Here $\nu, J$ may be dependent on $\eta$, while $\nu$ is independent on $j$.

\begin{proposition}\label{prop:induction}
Let $\{\Omega_j\}$ satisfy (\ref{eq:jets}) with degree $d$ and the outer neighborhood condition. Then for any $\epsilon>0$, after passing to a subsequence of $\{\Omega_j\}$, there exist some \(r_*>0\) and holomorphic injections
\(K_j:\Omega_j\to\C^2\) such that along that subsequence
\begin{equation}\label{eq:induction}
 \sup_{\Omega_j}|{K_j-\id}|<\eps,\qquad
 B_{r*}(K_j(x_j))\subset K_j(\Omega_j).
\end{equation}
The radius may depend on the subsequence and \(\eps\).
\end{proposition}

The induction variable is the lowest degree \(d\).  Throughout the proof,
\((\Omega_j,x_j)\) denotes the arbitrary sequence to the current
degree. The primes denote the data after one scaling. The alternatives in Section~\ref{sec:classes} describe the input.
For (\ref{eq:tube}) the scaled points may stay in the interior, in which
case no further induction is needed. Otherwise, we will show that the
scaled sequence satisfies (\ref{eq:tube}) at a strictly smaller degree.
The application to a single fixed domain is deferred to
Section~\ref{sec:glue}.

\subsection{The intermediate scale}\label{sec:scale}

Let \(\delta_\mu(z,w)=(\mu z,\mu^d w)\) for \(\mu\in\C\), and set
\begin{equation}\label{eq:scale}
 \lambda_j=
 \begin{cases}

 \max\left\{t_j^{1/d},\
        \max_{2\le\ell<d}\norm{P_{\ell,j}}^{1/(d-\ell)}\right\},\quad d>2,\\
        t_j^{1/d},\quad d=2,
        \end{cases}
 \qquad L_j=\delta_{\lambda_j},
\end{equation}
where $||P_{\ell,j}||$ is the coefficient norm of polynomial $P_{\ell,j}$. Then \(\lambda_j\to0\). Put \(\Omega'_j=L_j^{-1}\Omega_j\) and
\(x'_j=L_j^{-1}x_j=(0,-b_j)\). The numbers
\(b_j=t_j/\lambda_j^d\) are in \((0,1]\), and the polynomials
\(\lambda_j^{\ell-d}P_{\ell,j}\) for \(\ell<d\) have norm at most one.
By passing to a subsequence, we assume \(b_j\to b\) and
\[
 \rho'_j(X):=\lambda_j^{-d}\rho_j(L_jX)
      \longrightarrow \sigma'(X)=\Real W+Q'(Z),
 \qquad X=(Z,W),
\]
where \(Q'=P+\sum_{2\le\ell<d}\lim_j\lambda_j^{\ell-d}P_{\ell,j}\). By considering the Taylor's formula of $\rho_j$, the convergence of $\rho_j'$ is smooth on compact sets on $\C^2$.

For every point of \(\{\sigma'=0\}\), the nonzero real normal
derivative implies nearby zeros of \(\rho'_j\). Moreover, the complex tangent
vectors \((1,-\rho'_{j,Z}/\rho'_{j,W})\) at these zeros converge to
the corresponding limit tangent, and the limit Levi form on it is
\(Q'_{Z\bar Z}\ge0\). 

If \(b>0\), a fixed ball about \(x'_j\) already lies in \(\Omega'_j\) for all
large \(j\). If \(b=0\), by (\ref{eq:scale}), one lower‑degree homogeneous part has normalized norm one
along a further subsequence. Therefore, the lowest nonzero degree \(d'\) of \(Q'\)
is \(<d\), and its lowest term is subharmonic nonharmonic. Thus \(d'\) is even.
The remaining jets imply \eqref{eq:jets} with \(d'\) in place of \(d\).

\section{A holomorphic radial coordinate}\label{sec:sector}

Let $P$ be a real, subharmonic and nonharmonic homogeneous polynomial of
degree \(d\ge2\) on \(\C\). We use positive real homogeneity throughout.
Set \(R(z,w)=(|z|^d+|w|)^{1/d}\), then
\(R(\delta_\mu y)=|\mu|R(y)\).

\begin{proposition}\label{prop:sector}
For some \(\eps_0>0\), the punctured cone
\[
 \K=\{(z,w)\ne0:\Real w+P(z)\le\eps_0 R(z,w)^d\}
\]
is contained in an open set \(\E\) invariant under positive dilations.
Moreover, there is a holomorphic \(H:\E\to\{h:\Real h>0\}\) such that 
\begin{enumerate}
    \item  \(H(\delta_s y)=sH(y)\) for \(y\in\E\), \(s>0\).

\item  There exist  constants $C,\gamma>0$ such that \(\frac{1}{C}R\leq|H|\leq C R\) and
\(|\arg H|\le\pi/2-\gamma\) on $\mathcal{K}$.

\item  For \(y\in\E\), put \(\alpha=\arg H(y)\). Then 
\[
 y_t=\delta_{\exp(-i t\alpha)}y\in\E,\qquad
 H(y_t)=\exp(-it\alpha)H(y)
\]
hold for every \(0\le t\le1\).
\end{enumerate}
\end{proposition}

 We use the sector method of
Bedford and Forn\ae ss \cite{BF} (see also \cite{Noell} and the proof of
\cite[Proposition~2]{FRW}) to prove Proposition \ref{prop:sector}. 

Put \(p_*(\theta)=P(e^{i\theta})\) and
\(\mathscr L=\partial_\theta^2+d^2\). Since
\(\Delta P(re^{i\theta})=r^{d-2}\mathscr L p_*(\theta)\), the
nonnegative trigonometric polynomial \(\mathscr L p_*\) is nonzero,
and the  zero set \(F\) of $\mathscr{L}p_*$ on the circle is finite. Let
\[
 b_N(\theta)=1+\sum_{\alpha\in F}
             \exp\bigl(N(\cos(\theta-\alpha)-1)\bigr),
\]
and $f_{\alpha}(\theta)=\exp(N(\cos(\theta-\alpha)-1))$. Then $f''_{\alpha}(\alpha)+d^2f_{\alpha}(\alpha)=-N+d^2$ for each \(\alpha\in F\). If $|F|\geq2$, there exists $\delta>0$ such that $|\alpha'-\alpha|\geq\delta$ holds uniformly for $\alpha\neq\alpha'\in F$, thus $f_{\alpha'}(\alpha)=\exp(-N(1-\cos(\alpha'-\alpha)))=O(e^{-c_0N})$ and $f''_{\alpha'}(\alpha)+d^2f_{\alpha'}(\alpha)=O(N^2e^{-c_0N})$ with some $c_0>0$. Fix \(N\) large, then there exists a neighborhood $F'$ of $F$ such that \(\mathscr L b_N<0\) holds on $F'$, and \(\mathscr L p_*\) has a positive
minimum off that neighborhood. If \(F\) is empty take \(b_N=1\).

For sufficiently small \(t_0>0\), set
\[
 B(re^{i\theta})=t_0r^d b_N(\theta),\qquad
 P_0=P-B,\qquad p=p_*-t_0b_N .
\]
Then \(B\ge t_0|z|^d\), \(p\) is real analytic, and
\(p''+d^2p\ge c>0\) for some $c>0$.

\subsection{The surface of sectors}\label{sec:surface}

Set \(M_0=\{\Real w+P_0(z)<0\}\). For $\beta\in\C$, we consider the points $(z,w)\in M_0$ with \(w=\beta z^d\) and \(z\ne0\).
Let $z=re^{i\vartheta}$, then $\vartheta$ satisfies
\[
 g_\beta(\vartheta)=p(\vartheta)+\Real(\beta e^{i d\vartheta})<0.
\]
For $\beta\in\C$, we denote $N_{\beta}=\{\theta:g_{\beta}(\theta)<0\}$. Since \(g_\beta''+d^2g_\beta=p''+d^2p\ge c>0\), by integrating $g''_{\beta}+d^2g_{\beta}$ along the unit circle, we know that $g_{\beta}$ can not be negative on the whole unit circle.  Note that if $g_{\beta}(\theta)<0$, then $g''_{\beta}(\theta)>0$. 
Therefore, every negative component is an interval with two endpoints, and $N_{\beta}$ is a union of finite open intervals. Here the finiteness of open intervals follows from that $g_{\beta}$ is real analytic. Set $S_0=\{(\beta,C):\beta\in\C,\ C\ \text{is a connected component of $N_{\beta}$}\}$. Because $g''_{\beta}(\theta)>-d^2g_{\beta}(\theta)>0$ on each negative component, thus each negative component admits a unique
minimum. At each endpoint $\theta_{\pm}$ of negative component, we have $g_{\beta}(\theta_\pm)=0$ and $g'_{\beta}(\theta_-)<0<g'_{\beta}(\theta_+)$.  Note that each interval has length \(<\pi/d\). Indeed, if one started at \(\alpha\) and had length at least \(\pi/d\), integration by parts would imply
\[
 \begin{aligned}
 0&<\int_\alpha^{\alpha+\pi/d}
       (g_\beta''+d^2g_\beta)\sin(d(\vartheta-\alpha))\,d\vartheta\\
  &=d\bigl(g_\beta(\alpha)+g_\beta(\alpha+\pi/d)\bigr)\le0 .
 \end{aligned}
\]

Let \(\theta\) be the minimizer of one component and \(-u\) be
its value. By solving \(g_\beta(\theta)=-u\) and \(g_\beta'(\theta)=0\), then
\begin{equation}\label{eq:cylinder}
 \beta=e^{-i d\theta}\bigl(-p(\theta)-u+i p'(\theta)/d\bigr),
 \qquad \theta\in\R/2\pi\mathbb Z,\quad u>0 .
\end{equation}
Conversely, each such pair specifies one component for this \(\beta\). This implies that
\[
\varphi:\R/2\pi\mathbb Z\times(0,\infty)\to S_0,\quad \varphi(\theta,u)=(\beta(\theta,u),C_{\theta,u})
\]
is a bijection. We now endow $S_0$ with the cylindrical topology.
Therefore, we can use \(\beta\) as a local complex coordinate on this cylinder. Indeed, from (\ref{eq:cylinder}), we have
\begin{equation}\label{eq:de of beta}
    \beta_u=-e^{-i d\theta},\qquad
 \beta_\theta=i e^{-i d\theta}
       \bigl(du+(p''+d^2p)/d\bigr).
\end{equation}
These derivatives are real-linearly independent even for
\(u>-\epsilon\) with \(\epsilon>0\) small, and the chart transitions
are identities on overlaps. Two different components over the same
\(\beta\) remain distinct points of the surface.

To add a point \(o\) at \(u=\infty\), we use the coordinate
\begin{equation}\label{eq:xi}
 \xi=e^{i\theta}\bigl(u+p(\theta)-i p'(\theta)/d\bigr)^{-1/d},
 \qquad \beta=-\xi^{-d}.
\end{equation}
For large \(u\), we take the root positive on the positive real axis.
In \(v=u^{-1/d}e^{i\theta}\), we know that \(\xi=v+O(|v|^{d+1})\) with
real derivative \(I+O(|v|^d)\) by differentiating the smooth angular
factor.  By the inverse function theorem, such $\xi$ is a chart which is compatible with
\(\beta\) off \(o\). The resulting surface \(S\) is a topological
disk. For example, the map \((1+u)^{-1}e^{i\theta}\) extends to a
homeomorphism from $S$ onto  \(\D\) by sending \(o\)  to zero. By \eqref{eq:cylinder} and the
nonzero boundary derivative, its boundary \(u=0\) is
analytic in the enlarged surface. 

For \(z\ne0\) let \(\pi(z,w)\) select the component containing
\(\arg z\). The component continues locally since the endpoints are
simple and the angle is interior. Thus \(\pi\) is holomorphic in the
chart \(\beta=w/z^d\). We will check its extension to \(z=0\) in
Section~\ref{sec:axis}.

Let $S_{\eps}$ be the surface by uniformizing the slightly enlarged surface \(\{u>-\epsilon\}\) with \(o\)
included. For small $\epsilon>0$,  this surface is simply connected and noncompact. By uniformization theorem, this surface is conformal to
$\D$ or $\C$. In either chart, \(S\) is a bounded Jordan domain with real-analytic boundary. Then there exists a Riemann map \(\zeta:S\to\D\) with
\(\zeta(o)=0\). By Theorem A in \cite{Bell}, since $\partial S$ is real analytic, $\zeta$ and $\zeta^{-1}$ can extend conformally across the boundary by reflection.
In this coordinate, \(\beta\) is meromorphic with one pole of order
\(d\) at zero and its derivative has no zeros elsewhere, including the
boundary. Hence \(\zeta^{d+1}\beta'(\zeta)\) is holomorphic and
nonvanishing on a neighborhood of the closed disk. We then define
\begin{equation}\label{eq:psi}
 \psi(\zeta)=\zeta\bigl(\zeta^{d+1}\beta'(\zeta)\bigr)^{-1/d}
\end{equation}
on a slightly
larger disk. For \(\zeta=e^{i s}\), by differentiating  \eqref{eq:cylinder}, then
\begin{equation}\label{eq:zeta beta}
    \zeta\beta'(\zeta)=e^{-i d\theta}(p''+d^2p)\,\theta'(s)/d .
\end{equation}
By (\ref{eq:de of beta}),
\[
\operatorname{Im}\bigl(\overline{\beta_\theta}\beta_u\bigr)
=\operatorname{Im}\left(\left[-ie^{id\theta}A\right]\left[-e^{-id\theta}\right]\right)
=A>0,\qquad A=du+\frac{p''+d^2p}{d}.
\]
Hence the coordinates \((\theta,u)\) are positively oriented and \(u>0\) is the interior. As \(\theta\) increases along \(u=0\), the interior lies on the left, while \(\zeta=e^{is}\) traverses the disk counterclockwise, then we know that \(\theta'(s)>0\). Combining (\ref{eq:zeta beta}) with \(p''+d^2p>0\), we then get
\[
\arg\bigl(\zeta\beta'(\zeta)\bigr)=-d\theta(s)\pmod{2\pi}.
\]
By (\ref{eq:psi}), the argument of \(\psi^d=1/(\zeta\beta')\) is \(d\theta(s)\). After choosing a consistent \(d\)-th root, then
\begin{equation}\label{eq:psi and theta}
\arg\psi(e^{is})=\theta(s)\pmod{2\pi}.
\end{equation}

Next we compare the two endpoints. Let \(\theta_-<\theta<\theta_+\) be local lifts of the two endpoints of a negative interval on $S\setminus o$, where $\theta$ is a minimizer. Since the interval has length less than $\frac{\pi}{d}$, the differences $\theta_{\pm}-\theta$ are single valued. Because $\psi$ has a simple zero at $o$ and no other zeros, $\operatorname{arg}\psi$ and $\theta$ both increase $2\pi$ along a positively oriented generator. Thus their difference has a single-valued real lift, which we normalize to be zero on $u=0$ by using (\ref{eq:psi and theta}). From implicit differentiation of \(g_\beta(\theta_\pm)=0\), then
\begin{equation}
\partial_\beta\theta_\pm=-\frac{e^{id\theta_\pm}}{2g_\beta'(\theta_\pm)},\qquad
\partial_{\bar\beta}\partial_\beta\theta_\pm
=-\frac{(p''+d^2p)(\theta_\pm)}{4g_\beta'(\theta_\pm)^3}.
\end{equation}
At the left endpoint \(g_\beta'(\theta_-)<0\), then \(\theta_-\) is strictly subharmonic. At the right endpoint \(g_\beta'(\theta_+)>0\), then \(\theta_+\) is strictly superharmonic. Hence
\[
\theta_--\arg\psi\quad\text{is subharmonic},\qquad
\arg\psi-\theta_+\quad\text{is subharmonic}.
\]
Since $g''_{\beta}\geq c>0$ on negative component, then the Taylor's formula at the minimizer implies that $|\theta_{\pm}-\theta|\leq\sqrt{2u/c}$. Thus the single valued functions $f_-=(\theta_--\theta)-(\operatorname{arg}\psi-\theta)$ and $f_+=(\operatorname{arg}\psi-\theta)-(\theta_+-\theta)$  have boundary value zero.   Because \(\xi e^{-i\theta}u^{1/d}\to1\) uniformly and the fact that \(\psi/\xi\) has a nonzero limit, one verifies that these two functions are bounded near \(o\). Thus each of two functions can extends to a subharmonic function through $o$.  By applying the maximum principle  to them, we obtain
\begin{equation}\label{eq:angle}
\theta_-<\arg\psi<\theta_+.
\end{equation}
For $z\neq0$, let $\vartheta$ be the lift of $\operatorname{arg}z$ in the same interval. Since both $\vartheta,\operatorname{arg}\psi$ lie in $(\theta_-,\theta_+)$ and \(\theta_+-\theta_-<\pi/d\), then
\begin{equation}\label{eq:angle of h}
|\arg H|=|\vartheta-\arg\psi|<\frac{\pi}{d}\leq\frac{\pi}{2}
\end{equation}
with $H=\frac{z}{\psi}$.
\subsection{The normal axis and a larger cone}\label{sec:axis}

For \((z,w)\in M_0\) with \(z\ne0\), let \(\pi(z,w)\) be the point of \(\mathcal S\) corresponding to \((z,w)\), and define
\begin{equation}
H(z,w)=\frac{z}{\psi\bigl(\zeta(\pi(z,w))\bigr)}.
\end{equation}
Since \(\delta_s(z,w)=(sz,s^d w)\) keeps \(\beta=w/z^d\) invariant, it also keeps \(\pi\) invariant, and hence
\[
H(\delta_s y)=sH(y)\qquad(s>0).
\]

It remains to extend \(H\) to the normal axis \(z=0\). As \(|\beta|\to\infty\), (\ref{eq:cylinder}) shows that \(u\to\infty\) uniformly. For $(z,w)\in M_0$, if \(|\beta|\) is large, we  then have \(\Real w\le C|z|^d=C|w|/|\beta|\), thus \(-w\) lies near the right half-plane and one may take its principal \(d\)-th root. Let $z=|z|e^{i\theta}$ on its minimizing ray. By (\ref{eq:cylinder}), we get
\[
-w=|z|^d(u+p(\theta)-ip'(\theta)/d).
\]
Note that the factor in parentheses has positive real part for large $u$, thus (\ref{eq:xi}) implies that   $\xi=z/(-w)^{1/d}$ on this ray. Since the ratio of the two sides is a continuous $d$-th root of unity on the connected sector, thus equality
holds throughout the sector. This shows that \(\pi(0,w)=o\) is a holomorphic extension to \(z=0\). We then write
\[
H=(-w)^{1/d}h(\xi),\qquad h(\xi)=\frac{\xi}{\psi(\zeta(\xi))}
\]
near the normal axis. From (\ref{eq:xi}) and (\ref{eq:psi}), we know that  $h
^d=d\zeta\xi'(\zeta)/\xi(\zeta)\to d$. Let $z\to0$ along $w=-1$, while (\ref{eq:angle of h}) implies \(|\arg h(0)|\le\pi/d\). Therefore, we get
\begin{equation}
h(0)=d^{1/d}.
\end{equation}

Finally, we construct $\mathcal{E}$ and prove that $\mathcal{K}\subset\mathcal{E}$. For \(A\) large, we consider
\[
E_A=\bigl\{|w|>A|z|^d,\ \Real w<\eta|w|\bigr\},\qquad
\mathcal E= M_0\cup E_A.
\]
On \(E_A\), we use the normal-axis formula \(H=(-w)^{1/d}h(\xi)\). Note that \(|\xi|=|\beta|^{-1/d}<A^{-1/d}\) holds on $E_A$. For fixed \(\xi\), varying \(\arg(-w)\) makes the admissible interval for \(\arg H\) centered at \(\arg h(\xi)\) with half-width
\[
\frac{\pi/2+\arcsin\eta}{d}.
\]
If we choose \(A\) large enough, then \(|\xi|\) is small and \(h(\xi)\) is close to \(h(0)>0\), and this interval contains \(0\) and lies inside \((-\pi/2,\pi/2)\).

We now prove
\begin{equation}
\bigl\{\Real w+P(z)\le\varepsilon_0 R(z,w)^d\bigr\}\setminus\{0\}\subset\mathcal E
\end{equation}
for some $\varepsilon_0>0$.
There are two cases. If \(|w|\le A|z|^d\), then \(R^d=|z|^d+|w|\le(1+A)|z|^d\). We choose $\varepsilon_0$ such that
\[
\varepsilon_0(1+A)<t_0,\qquad \varepsilon_0(1+1/A)+C/A<\eta.
\]
Since \(P=P_0+B\) and \(B\ge t_0|z|^d\), then
\[
\Real w+P_0(z)
=\Real w+P(z)-B
\le\varepsilon_0R^d-t_0|z|^d
\le\bigl(\varepsilon_0(1+A)-t_0\bigr)|z|^d<0.
\]
Thus \((z,w)\in M_0\). If \(|w|>A|z|^d\), then \(|z|^d<|w|/A\), and the coefficients of \(P\) are bounded, which implies \(|P(z)|\le C|z|^d\le(C/A)|w|\) with some constant $C>0$. Moreover, we also have \(R^d=|z|^d+|w|\le(1+1/A)|w|\). Therefore,
\[
\Real w\le\varepsilon_0R^d-P(z)
\le\left[\varepsilon_0\left(1+\frac1A\right)+\frac{C}{A}\right]|w|.
\]
By taking \(A\) large and \(\varepsilon_0\) small such that the bracket is less than \(\eta\), we then obtain \(\Real w<\eta|w|\), and hence the point belongs to \(E_A\). This completes the desired inclusion. By compactness, \(\mathcal K\cap\{R=1\}\subset\subset\mathcal E\). Combining this with \(H(\delta_R y)=R H(y)\) and the weighted homogeneity of \(\delta_R\), the two uniform estimates in Proposition \ref{prop:sector} follow. Moreover, by (\ref{eq:psi}) and compactness of $\mathcal{K}\cap\{R=1\}$, there exists some $C>0$ such that 
\begin{equation}\label{eq:compare of hr}
    \frac{1}{C}R(y)\leq|H(y)|\leq CR(y)
\end{equation}
on \(\mathcal K\).
Combining this with (\ref{eq:angle of h}), we then get the conclusions of Proposition \ref{prop:sector} concerning \(|H|\) and \(|\arg H|\).

Finally, we prove (3) in Proposition \ref{prop:sector}. Let $(z,w)\in M_0$ with $z\neq0$ and $\beta=\frac{w}{z^d}$. Suppose $I=(\theta_-,\theta_+)$ is the corresponding interval with respect to $\operatorname{arg}z$ in Section \ref{sec:sector}. Set $\vartheta=\operatorname{arg}z$ and $\theta_0=\operatorname{arg}\psi(\zeta(\pi(y)))$. By (\ref{eq:angle}), both $\vartheta$ and $\theta_0$ lie in $I$ and $\alpha=\vartheta-\theta_0$. For each $0\leq t\leq1$, we know that $\beta=\frac{w}{z^d}=\frac{w_t}{z^d_t}$ with $y_t=(z_t,w_t)$ and $\operatorname{arg}z_t=(1-t)\vartheta+t\theta_0\in I$. Thus $\pi(y_t)=\pi(y)$ and $H(y_t)=\frac{e^{-it\alpha }z}{\psi(\zeta(\pi(y)))}=e^{-it\alpha}H(y)$. Fix $0<\eta<1$ in the definition of $E_A$. For $y\in E_A$, we put $B^*=\pi/2+\arcsin\eta, \phi = \operatorname{arg}(-w)$ and
$b=\operatorname{arg}h(\xi)$ with $\xi=z/(-w)^{1/d}$. Then $|\phi|<B^*<\pi$. By taking $A$ large enough such that $|db|<B^*$
and
$|b| + B^*/d < \pi/2$ for $|\xi|<A^{-1/d}$, then we get $\alpha=\phi/d+b$ and
$\phi-dt\alpha=(1-t)\phi+t(-db)\in(-B^*,B^*)$. Note that for $y_t=(e^{-it\alpha}z,e^{-itd\alpha}w)=(z_t,w_t)$, we have $|w_t|>A|z_t|^d$ and $\operatorname{Re} w_t=-|w|\cos(\phi-dt\alpha)<\eta |w_t|$. Thus $y_t\in\mathcal{E}$ and $H(y_t)=e^{-it\alpha}H(y)$ follows from direct computation.
\hfill\qedsymbol

\medskip

For \(0<\lambda,a\le1\), we define the following holomorphic maps
\begin{equation}\label{eq:maps}
 T_{\lambda,a}(y)=\delta_{1+a/(\lambda+H(y))}y,\qquad
 S_a(y)=\delta_{a/(1+H(y))}y 
\end{equation}
on \(\E\).
 Since \(\Real H>0\), then both $T_{\lambda,a}$ and $S_a$ are
holomorphic. Put
\[
 J(y)=\left(\frac{z}{H(y)},\frac{w}{H(y)^d}\right),
 \qquad y=(z,w).
\]

\begin{lemma}\label{lem:scalar}
Both maps in \eqref{eq:maps} take \(\E\) into itself, preserve \(J\),
and are injective. For \(h_i=H(y_i)\), \(y_i\in\K\), the scalar map
\(\tau(h)=h+ah/(\lambda+h)\) associated to \(T_{\lambda,a}\) satisfies
\[
 |\tau(h_1)-\tau(h_2)|\ge\sin\gamma\,|h_1-h_2| .
\]
\end{lemma}

\begin{proof}
By Proposition \ref{prop:sector}, we have \(|\arg h|\le\pi/2-\gamma\) on \(\mathcal K\). Since \(\lambda>0\) and \(\Real h>0\), then both  \(\lambda+h\) and \(\lambda+h+a\) lie in right half plane. If \(\arg h>0\), then
\[
0<\arg(\lambda+h+a)<\arg(\lambda+h)<\arg h,
\]
this implies that the sign of
\[
\arg\zeta=\arg(\lambda+h+a)-\arg(\lambda+h)
\]
is opposite of \(\arg h\) and $|\arg\zeta|\leq|\arg h|$. The same conclusion also holds when $\arg h<0$. Therefore, \(T_{\lambda,a}\) maps \(\mathcal E\) into itself and \(S_a\) also satisfies the same property, while
\begin{equation*}
H(T_{\lambda,a}(y))=\tau(h),\qquad
H(S_a(y))=\frac{ah}{1+h}.
\end{equation*}
By Proposition \ref{prop:sector}, we have $H(\delta_{\zeta}y)=\zeta H(y)$ for $y\in\mathcal{E}$ and $\zeta=re^{-it\operatorname{arg}H(y)}$ with $r>0,0\leq t\leq1$. For $h=H(y)$, we consider  $\zeta=1+\frac{a}{\lambda+h}$ with $\lambda,a>0$, then $\operatorname{arg}\zeta=-t\operatorname{arg}h$ with some $0\leq t\leq1$. This implies $H(\delta_{\zeta}y)=\zeta H(y)$ holds for such $\zeta$, and the same holds for $S_a$. Therefore, we get
\begin{equation*}
J(T_{\lambda,a}(y))=J(S_a(y))=J(y).
\end{equation*}
Note that
\begin{equation*}\label{eq:scalar}
 \tau(h_1)-\tau(h_2)
  =(h_1-h_2)\left(1+\frac{a\lambda}
                  {(\lambda+h_1)(\lambda+h_2)}\right).
\end{equation*}
Let \(u_i=\lambda/(\lambda+h_i)\). Since \(|\arg(\lambda+h_i)|\le\pi/2-\gamma\), then we get
\[
|\arg(u_1u_2)|\le\pi-2\gamma.
\]
Set \((a/\lambda)u_1u_2=re^{it}\), where \(r\ge0\) and \(|t|\le\pi-2\gamma\le\pi\). Then for any \(r\ge0\), we have
\[
|1+re^{it}|\ge(1+r)\cos\frac{t}{2}\ge \cos\frac{\pi-2\gamma}{2}=\sin\gamma.
\]
This implies
\begin{equation*}
|\tau(h_1)-\tau(h_2)|\ge \sin\gamma\,|h_1-h_2|,
\end{equation*}
and thus $\tau$ is injective on $H(\mathcal{K})$. The M$\ddot{\operatorname{o}}$bius transform \(h\mapsto ah/(1+h)\) is also injective. To prove $T_{\lambda,a}$ is injective on $\mathcal{E}$, we let $h_1$ and $h_2$ lie in the open right half plane. If $\tau(h_1)=\tau(h_2)$ with $h_1\neq h_2$, then $(\lambda+h_1)(\lambda+h_2)=-a\lambda$, which is impossible because both factors have arguments strictly between $-\frac{\pi}{2}$ and $\frac{\pi}{2}$. Therefore, $\tau$ is injective on the right half plane. If \(T_{\lambda,a}(y_1)=T_{\lambda,a}(y_2)\) for some $y_1, y_2\in\mathcal{E}$, by
\begin{equation*}
y=\bigl(H(y)J_1(y),\,H(y)^dJ_2(y)\bigr),
\end{equation*}
 then \(J(y_1)=J(y_2)\) and \(\tau(H(y_1))=\tau(H(y_2))\), which implies that \(H(y_1)=H(y_2)\). Therefore, \(y_1=y_2\) and \(T_{\lambda,a}\) is injective in $\mathcal{E}$. Moreover, the same conclusion also holds for \(S_a\). 
\end{proof}

\begin{lemma}\label{lem:separation}
Fix \(L>0\) and let \(y_1,y_2\in\K\) satisfy \(R(y_i)\le L\). Let
\(Y_i=T_{\lambda,a}(y_i)\) and \(s=\max_i R(Y_i)\).
Then \(s\le C_L\) and
\begin{equation}\label{eq:separation}
 |{Y_1-Y_2}|\ge c_Ls^{d-1}|{y_1-y_2}|.
\end{equation}
Moreover, \(|{T_{\lambda,a}(y)-y}|\le C_L a\) also holds in this range.
Here the constants are independent of \(a,\lambda\in(0,1]\), and
 \(T_{\lambda,a}-\id=O(a)\)
in every fixed \(C^m\) norm uniformly in \(\lambda\) on any compact subset of \(\E\).
\end{lemma}

\begin{proof}
First compare \(R(y)\) with \(R(Y)\). Note that we have
\[
R(Y)=|\zeta|R(y)
\]
with $\zeta=1+\frac{a}{\lambda+H(y)}$. Since \(\Real(1/(\lambda+H(y)))>0\), then
\(|\zeta|=|1+a/(\lambda+h)|>1\), i.e., \(R(Y)\ge R(y)\).
On the other hand, from \(\Real h>0\) and \(|\arg h|\le\pi/2-\gamma\), then
\[
|\lambda+h|^2=\lambda^2+2\lambda\Real h+|h|^2
\ge c(\lambda+|h|)^2,
\]
for some $c>0$ and hence
\[
|\zeta-1|=\frac{a}{|\lambda+h|}\le\frac{Ca}{\lambda+|h|}
\le\frac{C'a}{\lambda+R(y)}
\]
with some $C,C'>0$ from (\ref{eq:compare of hr}).
Therefore,
\begin{equation}\label{eq:diff of r}
R(Y)=|1+(\zeta-1)|R(y)
\le R(y)+C'a\,\frac{R(y)}{\lambda+R(y)}
\le R(y)+C'a.
\end{equation}
In particular, \(s\le L+Ca\le L+C\).

Now set \(h_i=H(y_i),J_i=J(y_i)\) and $V_i=\delta_{1/s}Y_i$. By Lemma \ref{lem:scalar}, we get \(J(Y_i)=J_i\) and \(H(Y_i)=\tau(h_i)\). Let \(\zeta_i = 1 + a/(\lambda + H(y_i))\) and \(v_i = \delta_{1/R(y_i)}y_i\). Set
\[
\mathcal A=\bigl\{\delta_{e^{-it\arg H(v)}}v:\ v\in\mathcal K,\ R(v)=1,\ 0\le t\le1\bigr\},
\]
we have
\[
a_i = \delta_{\zeta_i/|\zeta_i|}v_i \in\mathcal A, \qquad V_i = \delta_{r_i}a_i, \qquad r_i = R(Y_i)/s \in (0, 1], \qquad \max_i r_i = 1.
\]
And the functions \(H(V_i) = r_i H(a_i)\) and \(J(V_i) = J(a_i)\) are uniformly bounded.

We now prove the estimate
\begin{equation}\label{eq:bound of hj}
s^{-1}|H(Y_1)-H(Y_2)|+|J(Y_1)-J(Y_2)|
\le C|V_1-V_2|.
\end{equation}
Note that \(H(Y_i)=sH(V_i)\) and \(J(Y_i)=J(V_i)\), thus the above estimate is equivalent to
\[
|H(V_1)-H(V_2)|+|J(V_1)-J(V_2)|\le C|V_1-V_2|.
\]
If \(|V_1-V_2|\) is not smaller than a fixed small constant \(\rho_0\) with $0<\rho_0<\operatorname{dist}(\mathcal A,\C^2\setminus\mathcal{E})/2$, since $a_i\in\mathcal{A},H(V_i)=r_iH(a_i),J(V_i)=J(a_i)$, then $H(V_i)$ and $J(V_i)$ are uniformly bounded and the left-hand side is
\(\le C\le(C/\rho_0)|V_1-V_2|\). If \(|V_1-V_2|<\rho_0\), then both \(V_i\) lie in a fixed neighborhood of \(\mathcal A\), bounded away from the origin. On this neighborhood, \(H\) is smooth with bounded first derivatives, and \(J\), whose components are the quotients \(z/H\) and \(w/H^d\), is also smooth with bounded first derivatives. By integrating the derivatives of $H$ and $J$ along the line segment joining \(V_1\) and \(V_2\), we then know that left-hand side \(\le C|V_1-V_2|\). Thus the estimate holds.

Furthermore, from \(V_i=\delta_{1/s}Y_i\), we have
\(|V_1-V_2|\le\max(s^{-1},s^{-d})|Y_1-Y_2|\). By substituting this into (\ref{eq:bound of hj}), then
\begin{equation}\label{eq:optimal es}
s^{-1}|H(Y_1)-H(Y_2)|+|J(Y_1)-J(Y_2)|
\le C\max(s^{-1},s^{-d})|Y_1-Y_2|.
\end{equation}
Now we express \(|y_1-y_2|\) in terms of the differences of \(H(Y_i)\) and \(J(Y_i)\). Combining \(H(Y_i)=\tau(h_i)\) with Lemma \ref{lem:scalar}, we obtain
\begin{equation}\label{eq: dif of h}
|h_1-h_2|\le C|\tau(h_1)-\tau(h_2)|
=C|H(Y_1)-H(Y_2)|.
\end{equation}
Since \(R(y_i)\le R(Y_i)\le s\), then \(|h_i|\le Cs\) and \(|J_i|\le C\). Since $|h_1^d-h_2^d|\leq d(Cs)^{d-1}|h_1-h_2|$ and $|J_i|\leq C$, combining with
\[
y_i=(h_iJ_{i,1},\,h_i^dJ_{i,2}),
\]
we then get
\begin{equation}\label{eq:dif of y}
\begin{aligned}
|y_1-y_2|
\le C\Bigl(|h_1-h_2|+s|J_1-J_2|+s^{d-1}|h_1-h_2|+s^d|J_1-J_2|\Bigr).
\end{aligned}
\end{equation}
We next consider two cases.
\begin{itemize}
\item If \(0<s\le1\), then \(s^{d-1}\le1\) and \(s^d\le s\), thus the last estimate implies
\[
|y_1-y_2|\le C(s|J_1-J_2|+|h_1-h_2|)
 \le Cs\bigl(s^{-1}|H(Y_1)-H(Y_2)|+|J_1-J_2|\bigr).
\]
By (\ref{eq:optimal es}), we get
\[
|y_1-y_2|\le Cs\cdot s^{-d}|Y_1-Y_2|
 =C s^{1-d}|Y_1-Y_2|.
\]

\item If \(s\ge1\), by combining (\ref{eq: dif of h}), (\ref{eq:dif of y}) with \(|h_i|\le C R(y_i)\le CL\), we have
\[
|y_1-y_2|\le C_L\bigl(|H(Y_1)-H(Y_2)|+|J_1-J_2|\bigr).
\]
From (\ref{eq:optimal es}) and \(\max(s^{-1},s^{-d})=s^{-1}\), we get
\(|y_1-y_2|\le C'_L|Y_1-Y_2|\).
Since \(s\le L+C\), we may take
\(c_L\le C_L'^{-1}(L+C)^{1-d}\), thus we still have
\[
|Y_1-Y_2|\ge c_L s^{d-1}|y_1-y_2|.
\]
\end{itemize}

Finally, we prove the displacement estimate. By \(\zeta-1=a/(\lambda+h)\) and \(|\lambda+h|\ge c(\lambda+|h|)\), then
\[
|\zeta-1|\le \frac{Ca}{\lambda+R(y)}\le\frac{Ca}{R(y)}.
\]
The displacement of the first component is
\[
|(\zeta-1)z|\le \frac{Ca}{R(y)}|z|\le Ca.
\]
The displacement of the second component is
\[
|(\zeta^d-1)w|\le C_d\bigl(|\zeta-1|+|\zeta-1|^d\bigr)|w|
\le C_d\left(\frac{Ca}{R(y)}R(y)^d+\frac{C^da^d}{R(y)^d}R(y)^d\right)
\le C_La.
\]
Hence \(|T_{\lambda,a}(y)-y|\le C_La\). As for the \(C^m\) estimate, it suffices to note that  \(\Real H\ge c>0\) holds on any compact subset. By the chain rule, \(\zeta-1=a/(\lambda+H)\) and all its derivatives therefore are uniformly \(O(a)\).
\end{proof}
\section{Uniform neighborhoods after rescaling}\label{sec:outer}
Our main goal in this section is to prove the following result.
\begin{proposition}\label{prop:outer}
For any sequence $\{\Omega_j\}$ in Section~\ref{sec:induction}, the scaled domains
\(\Omega'_j\) satisfy \eqref{eq:tube} with limit \(\sigma'\).
In particular, if \(b=0\), then the new sequence has
the smaller degree \(d'\).
\end{proposition}

Fix \(\eta>0\). Our goal is to construct bounded pseudoconvex
domains \(V'_j\) and a number \(\nu'>0\), independent of \(j\), with
\[
 U_{\nu'}(\Omega'_j)\subset V'_j,\qquad
 V'_j\cap B_{r_{loc}}\subset\{\rho_j'<\eta\}.
\]
Write \(S(X)=1+|Z|^d+|W|\). For all small fixed \(r_0\) and
\(|{L_jX}|<3r_0\), we have
\begin{equation}\label{eq:error}
 |\rho'_j(X)-\sigma'(X)|\le(\omega_j+Cr_0)S(X),\qquad \omega_j\to0.
\end{equation}
Here $C$ is independent of small $r_0$ and large $j$. Indeed, we observe that
\begin{equation*}
\begin{aligned}
|\rho'_j(X)-\sigma'(X)|
\le \sum_{\ell=2}^d \bigl|\bigl|\lambda_j^{\ell-d}P_{\ell,j}-Q'_\ell\bigr|\bigr|\,|Z|^\ell+C\Bigl(\lambda_j|Z|^{d+1}+\lambda_j|Z|\,|W|+\lambda_j^d|W|^2\Bigr),
\end{aligned}
\end{equation*}
where \(Q'_d=P\) and $Q'_\ell$ is the $\ell$-homogeneous part of $Q'$. For each \(2\le\ell\le d\), we have \(|Z|^\ell\le1+|Z|^d\le S(X)\). Since \(|L_jX|<3r_0\), then
\[
\lambda_j|Z|<3r_0,\qquad \lambda_j^d|W|<3r_0.
\]
Thus
\[
\lambda_j|Z|^{d+1}=(\lambda_j|Z|)|Z|^d\le3r_0|Z|^d,
\]
\[
\lambda_j|Z|\,|W|=(\lambda_j|Z|)|W|\le3r_0|W|,
\]
\[
\lambda_j^d|W|^2=(\lambda_j^d|W|)|W|\le3r_0|W|.
\]
This proves (\ref{eq:error}).

\subsection{An outer domain for the limiting polynomial}\label{sec:outermodel}

Let \(\sigma'=\Real W+Q'(Z)\), where \(Q'\) is a real subharmonic polynomial of degree \(d\). Let \(P_{\mathrm{top}}\) be the $d$-homogeneous part  of \(Q'\). For  fixed \(r_{loc}>0\), we first construct a smooth \(B_1\ge 0\) which is arbitrarily small on \(|Z|\le r_{loc}\) and satisfies
\begin{equation}\label{eq:lower bound of q}
\Delta(Q'-B_1)\ge c(1+|Z|)^{d-2}
\end{equation}
for some \(c>0\). 
\begin{itemize}
\item If \(d=2\), we simply take \(B_1=0\). In this case, \(Q'\) itself is a quadratic subharmonic polynomial with no pure harmonic terms and \(\Delta Q'\ge c>0\), thus we get (\ref{eq:lower bound of q}).
\item If \(d>2\), let \(B\) be the function constructed in Section \ref{sec:sector} to the top-degree term \(P_{\mathrm{top}}\), then
\[
\Delta(P_{\mathrm{top}}-B)\ge c|Z|^{d-2}
\]
holds  for large \(|Z|\). Thus we know that
\[
\Delta(Q'-B)\geq c'|Z|^{d-2}
\]
holds outside a fixed disk.
Let \(\chi_0\) be a cutoff function that is \(0\) near \(0\) and \(1\) near infinity with $0\leq\chi_0\leq1$. Set
\[
B_1=\theta\bigl(\chi_0B-C_2|Z|^2+C_3\bigr).
\]
Since \(\Delta|Z|^2=4\), we then can choose \(C_2\) large enough such that 
\(\Delta(Q'-\chi_0B+C_2|Z|^2)\) has a uniform positive lower bound on the whole plane. After that, we take \(C_2\) sufficiently large also absorbs the derivative terms of the cutoff function. Since $d>2$ and $\chi_0$ equals 1 near $\infty$, combining with $B(Z)\geq t_0|Z|^d$, then 
\[
\max\{0,\sup_{Z\in\C}(C_2|Z|^2-\chi_0(Z)B(Z))\}
\]
is bounded above. Let \(C_3>\max\{0,\sup_{Z\in\C}(C_2|Z|^2-\chi_0(Z)B(Z))\}\), then $\chi_0B-C_2|Z|^2+C_3$ is nonnegative. Finally, we take \(\theta\in(0,1)\)  small enough such that \(B_1\) is arbitrarily small on \(|Z|\le r_{loc}\). Moreover,
\[
Q'-B_1=(1-\theta)Q'
 +\theta\bigl(Q'-\chi_0B+C_2|Z|^2-C_3\bigr).
\]
The Laplacian of the first term is nonnegative. For the second term, because \(4C_2\) is large, the Laplacian is positive on compact sets. Moreover,  it is controlled by \(P_{\mathrm{top}}-B\) at infinity, thus its Laplacian has a lower bound \(c'(1+|Z|)^{d-2}\) and  (\ref{eq:lower bound of q}) holds.
\end{itemize}
Let
\begin{equation*}
A(Z,W)=(1+|Z|^{2d}+|W|^2)^{1/2},\qquad
r=\sigma'-B_1-\kappa A,\qquad
\mathcal U=\{r<0\},
\end{equation*}
where \(\kappa>0\) is to be chosen sufficiently small. We now verify pseudoconvexity and the two inclusion relations.
 Since
\[
r_W=\frac12-\kappa A_W,\qquad |A_W|\le\frac12,
\]
by taking \(\kappa<1/2\), we then get \(|r_W|\ge1/4\). Thus the boundary of \(\mathcal U\) is a graph of $\operatorname{Re}W$ over $(Z,\operatorname{Im}W)$.
Combining the definitions of \(Q'\) and \(B_1\) with \(A_Z=O(|Z|^{d-1})\), then
\begin{equation*}
|r_Z|\le C(1+|Z|)^{d-1}.
\end{equation*}
If \(v=(v_Z,v_W)\) is a complex tangent vector on the boundary, i.e. \(r_Zv_Z+r_Wv_W=0\), then
\begin{equation}\label{eq:upper bound of v}
|v_W|\le C(1+|Z|)^{d-1}|v_Z|.
\end{equation}
If \(v_Z=0\), then \(r_W\ne0\) implies \(v_W=0\), thus every nonzero complex tangent vector has \(v_Z\ne0\). We now compute the complex Hessian of \(A\). From
\[
\partial_Z A=\frac{d|Z|^{2d-2}\bar Z}{2A},\qquad
\partial_W A=\frac{\bar W}{2A},
\]
direct differentiation  then implies
\[
\mathcal L_A(v)\le C\frac{|Z|^{2d-2}|v_Z|^2+|v_W|^2}{A}.
\]
Combining \(A\ge c(1+|Z|^d)\) with (\ref{eq:upper bound of v}), then we get
\begin{equation*}
\mathcal L_A(v)
\le C'(1+|Z|)^{d-2}|v_Z|^2.
\end{equation*}

Let \(v\) be a nonzero complex tangent vector of $\partial\mathcal{U}$, since the Levi form of \(\Real W\) vanishes and \(B_1\) depends only on \(Z\), thus
\[
\mathcal L_{\sigma'-B_1}(v)
=\partial_Z\partial_{\bar Z}(Q'-B_1)|v_Z|^2
=\frac14\Delta(Q'-B_1)|v_Z|^2
\ge c_1(1+|Z|)^{d-2}|v_Z|^2.
\]
This implies
\[
\mathcal L_r(v)=\mathcal L_{\sigma'-B_1}(v)-\kappa\mathcal L_A(v)
\ge\bigl(c_1-\kappa C'\bigr)(1+|Z|)^{d-2}|v_Z|^2>0
\]
provided \(\kappa\) is sufficiently small. Therefore, the boundary of \(r\) is strictly Levi positive in complex tangential directions.

 For fixed \(Z,\operatorname{Im} W\), we have
\[
\frac{\partial r}{\partial(\Real W)}
=1-\kappa\frac{\Real W}{A}\ge1-\kappa>0.
\]
Thus \(\mathcal U=\{r<0\}\) is a connected subgraph over \(\Real W\). By the Levi criterion (see \cite[Theorem 2.6.12]{Hor}), \(\mathcal U\) is pseudoconvex. Set \(c_0=\kappa/\sqrt3\). By Cauchy--Schwarz in \(\mathbb R^3\), then
\[
1+|Z|^d+|W|\le\sqrt3\,(1+|Z|^{2d}+|W|^2)^{1/2}=\sqrt3\,A,
\]
i.e. \(S(X)\le\sqrt3 A\), and hence \(c_0S(X)\le\kappa A\). If \(\sigma'(X)<c_0S(X)\), since \(B_1\ge0\), then
\[
r(X)=\sigma'(X)-B_1(X)-\kappa A(X)<\kappa A-\kappa A=0.
\]
This implies
\begin{equation*}
\{\sigma'<c_0S\}\subset\mathcal U.
\end{equation*}
On the other hand, we can take \(B_1\) sufficiently small such that $B_1<\eta/4$ on $B_{r_{loc}}$ and \(\kappa\) sufficiently small makes \(\kappa A<\eta/4\) on the set \(|X|\le r_{loc}\). If \(X\in\mathcal U\cap B_{r_{loc}}\), then we get
\[
\sigma'(X)<B_1(X)+\kappa A(X)<\frac{\eta}{2}<\eta
\]
and
\begin{equation}\label{eq:subset}
\mathcal U\cap B_{r_{loc}}\subset\{\sigma'<\eta/2\}.
\end{equation}

\subsection{Preserving a fixed thickness}\label{sec:thickness}
Fix the constants $C_1$ and $C_4$ in (\ref{eq:lip estimate}).
 Let \(r_0\)
small enough such that \(3r_0<r_{\rm loc}\) and $Cr_0\leq\frac{c_0}{8C_1}$, and then \(j\) large enough
such that \(\omega_j<c_0/(8C_1)\).
Suppose
\(\mathcal A_{r_0}=\{x:r_0\le|{x}|\le2r_0\}\), there is some \(m_0>0\)
such that
\[
 \lambda_j^d S(L_j^{-1}x)=\lambda_j^d+|z|^d+|w|\ge m_0 
\]
on whole $\mathcal{A}_{r_0}$.
Put \(\eta_*=c_0m_0/4\). By the hypotheses of
Section~\ref{sec:classes}, we then get bounded pseudoconvex domains \(V_j\)
and a number \(\nu>0\), independent of \(j\), such that
\[
 U_\nu(\Omega_j)\subset V_j,\qquad
 \rho_j<\eta_*\quad\text{on }V_j\cap\mathcal A_{r_0}.
\]

For \(x=L_jX\in V_j\cap\mathcal A_{r_0}\), inequality \eqref{eq:error} implies
\[
 \sigma'(X)<\rho'_j(X)+\frac{c_0}{4}S(X)=\lambda_j^{-d}\rho_j(x)+\frac{c_0}{4}S(X)<\frac{c_0m_0}{4\lambda_j^d}+\frac{c_0}{4}S(X)
            \le\frac{c_0}{2}S(X).
\]
Since \(c_0=\kappa/\sqrt3\), we have
\(\sigma'(X)<\frac{c_0}{2}S(X)<c_0S(X)\leq\kappa A(X)\),
hence \(X\in\mathcal U\). That is, on the annulus
\(r_0\le|L_jX|\le2r_0\),
\begin{equation}\label{eq:deduce}
L_jX\in V_j\quad\Longrightarrow\quad X\in\mathcal U.
\end{equation}
Define
\begin{equation}\label{eq:definition of neigh}
\widetilde V_j=L_j^{-1}(V_j)\cap\Bigl(\mathcal U\cup\bigl\{|L_jX|>r_0\bigr\}\Bigr).
\end{equation}
It admits two descriptions as an open pseudoconvex set. On the set
\(|L_jX|<2r_0\), by (\ref{eq:deduce}), it equals the intersection of the two
pseudoconvex sets \(L_j^{-1}(V_j)\) and \(\mathcal U\). On the set
\(|L_jX|>r_0\), it equals \(L_j^{-1}(V_j)\). Since the two descriptions agree
on the overlapping annulus,  by the intersection theorem \cite[Theorem 2.6.9, Theorem 2.6.10]{Hor} and
the locality theorem for pseudoconvex sets, every connected component of
\(\widetilde V_j\) is pseudoconvex.

Next we prove that there is a thickness \(\nu'>0\), independent of \(j\),
such that \(U_{\nu'}(\Omega'_j)\subset\widetilde V_j\). For \(|{X-Y}|<\nu'\le1\), the polynomial bound on the first
derivatives of \(Q'\) implies that there exist constants \(C_1\ge1\), \(C_4>0\) such that
\begin{equation}\label{eq:lip estimate}
    S(Y)\le C_1S(X),\qquad
 |\sigma'(X)-\sigma'(Y)|\le C_4\nu'S(X).
\end{equation}
These constants are independent of the cutoff radius. We now choose \(0<\nu'\le1\) such that
\(C_4\nu'<c_0/4\). Let \(Y\in\Omega'_j\) and \(|X-Y|<\nu'\). Then
\begin{itemize}
\item Since \(|L_j(X-Y)|\le\lambda_j\nu'<\nu\) holds for large \(j\) and $U_\nu(\Omega_j)\subset V_j$, we get \(L_jX\in V_j\).
\item If \(|L_jX|>r_0\), then (\ref{eq:definition of neigh}) means \(X\in\widetilde V_j\).
\item If \(|L_jX|\le r_0\), then \(|L_jY|<2r_0\) and
\(Y\in\Omega'_j\Rightarrow\rho'_j(Y)<0\). By (\ref{eq:error}), the following 
\[
\sigma'(Y)\le \rho'_j(Y)+\frac{c_0}{4C_1}S(Y)
 \le\frac{c_0}{4C_1}S(Y)\le\frac{c_0}{4}S(X)
\]
holds for \(j\)
sufficiently large. By the Lipschitz estimate in (\ref{eq:lip estimate}), then
\[
\sigma'(X)\le\sigma'(Y)+|\sigma'(X)-\sigma'(Y)|
 <\frac{c_0}{4}S(X)+C_4\nu'S(X)
 <\frac{c_0}{2}S(X)<\kappa A(X),
\]
thus \(X\in\mathcal U\) and hence \(X\in\widetilde V_j\).
\end{itemize}
Therefore,
\begin{equation*}
U_{\nu'}(\Omega'_j)\subset\widetilde V_j.
\end{equation*}
Since the set \(U_{\nu'}(\Omega'_j)\) is connected,  it therefore lies in a single
bounded pseudoconvex component of \(\widetilde V_j\), which we denote by
\(V'_j\). Finally, since \(L_jB_{r_{loc}}\subset B_{r_0}\) for sufficiently
large \(j\), and if \(X\in V'_j\cap B_{r_{loc}}\), then
\(|L_jX|\le r_0\). This implies  \(X\in\mathcal U\) from (\ref{eq:definition of neigh}). We then get
 \(\sigma'(X)<\eta/2\) by (\ref{eq:subset}). Because $\rho_j'$ converges to $\sigma'$ uniformly on $\overline{B}_{r_{loc}}$, thus
 \begin{equation}\label{eq:newtube}
U_{\nu'}(\Omega'_j)\subset V'_j,\qquad
V'_j\cap B_{r_{loc}}\subset\{\rho_j'<\eta\}
\end{equation}
for sufficiently large $j$. This proves Proposition \ref{prop:outer}.
\hfill\qedsymbol

\medskip

We now return to the current sequence \((\Omega_j,x_j)\) at
degree \(d\). Let \(x=(z,w)\) and assume \(r>0\) small enough such that \(2r<1\).
For the correction below, we choose outer neighborhoods \(V_j\) of
\(\Omega_j\) from its hypotheses. These may be
chosen afresh. As in Section~\ref{sec:thickness}, we can require any
fixed small upper bound on \(\rho_j\) on a fixed smaller ball about
zero, and we accommodate the extra requirement in the next
proof by taking the smaller tolerance in
\eqref{eq:tube}.

\begin{lemma}\label{lem:solution}
For fixed sufficient small $r>0$, the outer domains \(V_j\) can be chosen with a common tube thickness
\(\nu>0\) such that the following hold: Let \(\alpha_j\) be smooth,
\(\dbar\)-closed \((0,1)\)-forms on \(V_j\) for sufficiently large $j$, supported relative to
\(V_j\) in \(r\le|{x}|\le2r\) with
\(||{\alpha_j}||_{C^1(V_j)}\le C_0a\). There are solutions with
\begin{equation}\label{eq:solution}
 \dbar u_j=\alpha_j,\qquad
 ||{u_j}||_{L^2(V_j)}\le Ca,\qquad \ord_0 u_j\ge d+1 .
\end{equation}
Here \(\ord_0\) refers to the holomorphic germ of \(u_j\) near zero.
The solutions also satisfy the interior estimates (\ref{eq:upper bound of uj}) and (\ref{eq:upper bound of gradient})
below. All constants are independent of \(j\) and \(0<a\le1\).
\end{lemma}

\begin{proof}
To solve the $\bar{\partial}$-equation, we first construct a strictly
plurisubharmonic weight $\Phi_{j,\tau}$ with a uniform upper
bound. Let $P$ be the limit polynomial of $P_{d,j}$ in (\ref{eq:jets}), then $P$ is subharmonic without harmonic terms. By applying Proposition \ref{prop:sector} to \(P\), we then get \(H\) and a cone constant \(\varepsilon_0\). 

Let $0<\varepsilon<\min\{\varepsilon_0,1/4\}$ and $r_0$ small enough such that $\overline{B}_{2r_0}\subset B_{r_{loc}}$. By (\ref{eq:jets}) and (\ref{eq:tube}), we have
\[
\operatorname{Re} w+P(z)\leq \varepsilon R(x)^d+\eta+o_j(1)
\]
for each $x=(z,w)\in V_j\cap B_{2r_0}$, where the reminder is bounded by $Cr_0R(x)^d$. For sufficient small $M>0$, let $y=(z,w-M)$. By the outer neighborhood condition, we can choose $j$ large enough such that $\eta+o_j(1)\leq M/4$. Since $R(x)^d\leq R(y)^d+M$, then
\[
\operatorname{Re}y_w+P(y_z)\leq\varepsilon R(y)^d-(3/4-\varepsilon)M\leq\varepsilon R(y)^d-M/2.
\]
Thus \((z,w-M)\) lies in the cone \(\mathcal K\) of Proposition \ref{prop:sector}, and hence
\[
h(x)=H(z,w-M)
\]
is holomorphic on $V_j\cap B_{2r_0}$. For $x$ satisfying $r_0\leq |x|<2r_0$, if $M<r_0/2$, then $R(y)$ is bounded from below by a positive constant that is independent on $r_0,d$. Thus there exists $m>0$, which is dependent on $r_0$ and $d$, such that $\operatorname{Re}h(x)\geq m$ for such $x$ from Proposition \ref{prop:sector}. For $x$ satisfying $|x|\leq2r$, we have $R(y)^d\leq (2r)^d+2r+M$. Thus we can choose $r$ small enough and then choose $M$ small enough such that $\operatorname{Re}h(x)\leq m/4$ for $|x|\leq 2r$.

For $0<\tau\leq 1$, we define
\begin{equation*}
\phi_\tau(x)
=|x|^2+(d+2)\log(|x|^2+\tau)-A\Real h(x)
\end{equation*}
on $V_j\cap B_{r_{loc}}$. If $r\leq|x|\leq2r$, then $\phi_\tau(x)\geq (d+2)\log r^2-Am/4=:m_1$. If $r_0\leq |x|< 2r_0$, then $\phi_{\tau}\leq4r_0^2+(d+2)\log(1+4r_0^2)-Am=:m_2$. Choose $A$ large enough such that $m_1\geq m_2+4$, and set $L=\frac{m_1+m_2}{2}$.

We now take a smooth convex nondecreasing \(\chi\) such that  it equals \(\max(0,t)\) outside \([-1,1]\), and define the following piecewise
\begin{equation*}
\Phi_{j,\tau}(x)=
\begin{cases}
\phi_\tau(x)+\dfrac{|x|^2}{1+\sup_{V_j}|x|^2}, & |x|\le r,\\[1.2ex]
L+\chi\bigl(\phi_\tau(x)-L\bigr)+\dfrac{|x|^2}{1+\sup_{V_j}|x|^2},
& r<|x|<2r_0,\\[1.2ex]
L+\dfrac{|x|^2}{1+\sup_{V_j}|x|^2}, & |x|\ge 2r_0
\end{cases}
\end{equation*}
on $V_j$. Then $\Phi_{j,\tau}$ is smooth and strictly plurisubharmonic. Let \(\alpha_j\) be a smooth \(\bar\partial\)-closed \((0,1)\)-form on \(V_j\), supported in the annulus \(r\le|x|\le2r\) with \(||\alpha_j||_{C^1}\le C_0a\). Note that there exists $C>0$ such that 
\[
\sup_{V_j}\Phi_{j,\tau}\leq C
\]
and 
\[
\Phi_{j,\tau}\geq -C,\quad i\bar{\partial}\partial\Phi_{j,\tau}\geq i\bar{\partial}\partial|x|^2
\]
on $V_j\cap\{r\le|x|\le2r\}$. Moreover, $\Phi_{j,\tau}(x)=|x|^2+(d+2)\log(\tau+|x|^2)+O(1)$ on a neighborhood $B_{\delta}$ of $0$. Here $C$ and $O$ are independent on $j,\tau$.

 Suppose $\mu_{j,\tau}$ is the smallest eigenvalue of the complex Hessian of $\Phi_{j,\tau}$. On the support annulus of $\alpha_j$, since $i\bar{\partial}\partial\Phi_{j,\tau}\geq i\bar{\partial}\partial|x|^2$, then there exists $c>0$, independent on $j,\tau$, such that $\mu_{j,\tau}\geq c>0$. By H\"ormander's weighted \(L^2\) estimate \cite[Lemma 4.4.1]{Hor}, there exists a solution \(u_{j,\tau}\) satisfying
\[
\bar\partial u_{j,\tau}=\alpha_j
\]
and
\begin{equation}\label{eq:l2 estimate}
\int_{V_j}|u_{j,\tau}|^2e^{-\Phi_{j,\tau}}
\le 2\int_{V_j}\frac{|\alpha_j|^2}{\mu_{j,\tau}}e^{-\Phi_{j,\tau}}
\le C'a^2
\end{equation}
with constant $C'>0$ which is independent on $j,\tau$.
The right-hand side comes only from the fixed support annulus, while  \(\mu_{j,\tau}\ge c\) and \(\Phi_{j,\tau}\) has uniform upper and lower bounds on this annulus, thus the right-hand side is \(O(a^2)\). Since \(\Phi_{j,\tau}\) has a uniform upper bound \(C_{\Phi}\) on \(V_j\), the left-hand side implies
\begin{equation}\label{eq:upper estimate}
\int_{V_j}|u_{j,\tau}|^2\le e^{C_{\Phi}}\int_{V_j}|u_{j,\tau}|^2e^{-\Phi_{j,\tau}}\le C''a^2.
\end{equation}
Fix \(j\) and let \(\tau\to0\). By (\ref{eq:upper estimate}), \(\{u_{j,\tau}\}\) is bounded in \(L^2(V_j)\),  we then can take a weakly convergent subsequence
\[
u_{j,\tau}\rightharpoonup u_j\qquad\text{in }L^2(V_j).
\]
Moreover, \(\bar\partial u_j=\alpha_j\) in the distributional sense. We next show that \(u_j\) satisfies a weighted integrability condition near the origin. To do this, we take \(0<\delta<\min(r,\nu)/2\). Since
\[
\Phi_{j,\tau}=|x|^2+(d+2)\log(|x|^2+\tau)+O(1),\quad x\in B_{\delta}
\]
with a uniform bound on the reminder. For any fixed \(0<\rho<\delta\),  we have \(\Phi_{j,\tau}\to\Phi_{j,0}\) uniformly on the annulus \(\rho\le|x|\le\delta\). By weak lower semicontinuity and (\ref{eq:l2 estimate}), after letting \(\rho\to0\) and using monotone convergence, we then get
\begin{equation}\label{eq:weight l2}
\int_{B_\delta}|u_j(x)|^2e^{A\operatorname{Re}h(x)-\left(1+\frac{1}{1+\sup_{V_j}|x|^2}\right)|x|^2}\,
|x|^{-2(d+2)}\,dx<\infty.
\end{equation}
Since \(h\) is bounded on \(B_\delta\), (\ref{eq:weight l2}) implies
\begin{equation}\label{eq:upper of u}
\int_{B_\delta}|u_j|^2|x|^{-2(d+2)}\,dx<\infty.
\end{equation}
On the other hand, since \(\alpha_j\) is supported in \(r\le|x|\le2r\) and \(\delta<r/2\), then \(\bar\partial u_j=0\) in \(B_\delta\). By Weyl's lemma, \(u_j\) is holomorphic on \(B_\delta\).

We now show that $\operatorname{ord_0}u\geq d+1$. Let \(m=\ord_0u_j\) be the degree of the lowest nonzero homogeneous term of \(u_j\) at \(0\). Since $u_j$ is holomorphic on $B_\delta$, either its germ is zero or write \(u_j=P_m+O(|x|^{m+1})\) with \(P_m\not\equiv0\) is a homogeneous polynomial of degree \(m\). Note that $t^{-m}u_j(tw)\to P_m(w)$ uniformly on the three dimensional unit sphere $S^3$ in the latter case. Then  we have$\int_{S^3}|u_j(tw)|^2dw\geq c_jt^{2m}$ for small $t$. Combining with (\ref{eq:upper of u}), then
\[
\int_0^\delta r^{2m}\,r^{-2(d+2)}\,r^3\,dr
=\int_0^\delta r^{2m-2d-1}\,dr<\infty.
\]
This requires the exponent to satisfy
\[
2m-2d-1>-1
\quad\Longleftrightarrow\quad
m>d,
\]
thus
\begin{equation*}
\ord_0u_j\ge d+1.
\end{equation*}

From \(\bar\partial u_j=\alpha_j\), then
\begin{equation*}
\Delta u_j=4\sum_{\ell=1}^2\partial_{x_\ell}(\alpha_j)_{\bar\ell}
\end{equation*}
in the distributional sense.
Since \(\alpha_j\) is smooth and supported, relative to $V_j$, in the fixed annulus with \(||\alpha_j||_{C^1}\le C_0a\), we have
\[
||\Delta u_j||_{L^\infty(V_j)}\le Ca.
\]
Inequality (\ref{eq:upper estimate}) also implies \(||u_j||_{L^2(V_j)}\le Ca\).
 Note that every point \(x\) inside \(U_{\delta_1}(\Omega_j)\) with \(\delta_1<\nu/4\) has a ball \(B_{\rho}(x)\subset V_j\) of fixed radius \(\rho\). We then take a cutoff \(\eta\) on this ball that equals to \(1\) on the ball of radius \(\rho/2\) and set \(f=\eta\Delta u_j\). Let \(N_f\) be the Newton potential of \(f\) in four-dimensional real space with kernel \(c|x-y|^{-2}\) and gradient kernel \(O(|x-y|^{-3})\). Since \(|x|^{-2}\) and \(|x|^{-3}\) are locally integrable in \(\mathbb R^4\), we have
\[
||N_f||_{L^\infty}\le Ca,\qquad ||\nabla N_f||_{L^\infty}\le Ca.
\]
Thus \(u_j-N_f\) is harmonic on the ball of radius \(\rho/2\), and its \(L^2\) norm is \(O(a)\). From the mean value formula and Cauchy estimates for harmonic functions, we know that value and gradient of $u_j-N_f$ at the center of the ball are both \(O(a)\). Therefore,
\begin{equation}\label{eq:upper bound of uj}
||u_j||_{C^1(U_{\delta_1}(\Omega_j))}\le Ca.
\end{equation}
Finally, take $0<\delta_1<\min\{\nu/4,\delta/2\}$. Since \(\ord_0u_j\ge d+1\), by expanding \(u_j\) in a Taylor series at \(0\) on \(B_{\delta_1}\) and using Cauchy estimates to control the remainder, we obtain
\begin{equation}\label{eq:upper bound of gradient}
|Du_j(x)|\le Ca|x|^d,\qquad x\in B_{\delta_1}.
\end{equation}
\end{proof}

\section{A holomorphic injection on a neighborhood}\label{sec:glue}

Now we return to the scale \(\lambda_j\) in \eqref{eq:scale} and to the
degree \(d\) at the current stage. Let  \(\K\) be the cone for the lowest
term \(P\) in Proposition \ref{prop:sector} and define the open set
\[
 W_j=L_j\bigl(U_4(\Omega'_j)\bigr).
\]
We then have two inclusions:
\begin{enumerate}
    \item \(W_j\subset U_{4\lambda_j}(\Omega_j)\). If \(X\in U_4(\Omega'_j)\), we can choose \(X'\in\Omega'_j\) such that \(|X-X'|<4\). Note that the Lipschitz constant of \(\delta_{\lambda_j}\) in the Euclidean norm does not exceed \(\lambda_j\), thus 
\[
|\delta_{\lambda_j}Y|^2
=\lambda_j^2|Y_z|^2+\lambda_j^{2d}|Y_w|^2
\le\lambda_j^2|Y|^2
\]
and hence \(|L_jX-L_jX'|<4\lambda_j\). Since \(L_jX'\in\Omega_j\), we have \(L_jX\in U_{4\lambda_j}(\Omega_j)\). 
\item \(L_j\overline{B}_3\subset W_j\). Since \(0\in\partial\Omega'_j\), then we have
\[
\operatorname{dist}(X,\Omega'_j)\le |X|+\operatorname{dist}(0,\Omega'_j)\leq3<4
\]
for any \(X\in B_3\). This means \(X\in U_4(\Omega'_j)\), i.e. \(L_jX\in W_j\).
\end{enumerate}

\begin{proposition}\label{prop:one}
There is \(a_*>0\) such that for each fixed \(0<a<a_*\) there are
holomorphic injections \(F_j:W_j\to\C^2\) with
\(\sup_{W_j}|{F_j-\id}|\le Ca\) for all large \(j\).
Moreover, \(F_j\circ L_j\) converges uniformly to an
injective map on \(\overline B_3\). Here the constants \(a_*,C\) are independent of \(j\).
\end{proposition}

Fix \(0<\epsilon_1<\min(1,\eps_0)/4\). We choose a small fixed
\(r>0\) with \(4r<\min(1,r_{\rm loc})\).
\begin{lemma}\label{lem:translate}
    Let \(c_j=(0,A_0\lambda_j^d)\). For sufficiently small  $r>0$, there exists $A_0>0$ such that 
    \begin{equation}\label{eq:translate}
 \Real y_w+P(y_z)\le\epsilon_1 R(y)^d-\lambda_j^d,\qquad
 y=x-c_j=(y_z,y_w),\quad x\in W_j\cap B_{3r}
\end{equation}
holds for all sufficiently large $j$.
\end{lemma}

\begin{proof}
     By the definition of \(W_j\), there exists \(x'=(z',w')\in\Omega_j\) such that
\[
\left|L_j^{-1}(x-x')\right|<4,
\]
that is,
\begin{equation*}
|z-z'|\le4\lambda_j,\qquad |w-w'|\le4\lambda_j^d.
\end{equation*}
Since \(x\in B_{3r}\), then \(x'\in B_{3r+4\lambda_j}\subset B_{4r}\) for sufficiently large \(j\). Combining \(\rho_j(x')<0\) with (\ref{eq:jets}), then
\begin{equation}\label{eq:taylor}
\Real w'+\sum_{\ell=2}^d P_{\ell,j}(z')
+O\bigl(|z'|^{d+1}+|z'|\,|w'|+|w'|^2\bigr)<0.
\end{equation}
By standard Young's inequality, 
\begin{equation}\label{eq:young}
\lambda_j^{d-k}|z|^k
\le \varepsilon|z|^d+C_\varepsilon\lambda_j^d
\end{equation}
for \(0\le k\le d-1\), where \(\varepsilon>0\) can be chosen arbitrarily small and \(C_\varepsilon\) depends only on \(\varepsilon,d\). We now estimate the difference of $\operatorname{Re}w+P(z)$ and $\rho_j(x')$. The linear term satisfies \(|\Real(w-w')|\le4\lambda_j^d\).
 By the homogeneity of \(P\) and $|\nabla P(\zeta)|=O(\zeta^{d-1})$, after integrating $D P$ along the segment joining $z$ and $z'$, then we obtain
\[
|P(z)-P(z')|
 \le C\lambda_j\bigl(|z|+\lambda_j\bigr)^{d-1}
 \le\varepsilon|z|^d+C_\varepsilon\lambda_j^d.
\]
Moreover, $|(P_{d,j}-P)(z')|\leq o_j(1)(|z|+\lambda_j)^d$ on \(B_{4r}\).
 By the definition of \(\lambda_j\), \(||P_{\ell,j}||\le\lambda_j^{d-\ell}\) for \(2\le\ell<d\). Hence
\[
|P_{\ell,j}(z')|
 \le C\lambda_j^{d-\ell}\bigl(|z|+\lambda_j\bigr)^\ell
 \le\varepsilon|z|^d+C_\varepsilon\lambda_j^d.
\]
The last inequality comes from expanding \((|z|+\lambda_j)^\ell\) first and then applying (\ref{eq:young}) term by term.
 For $(z',w')\in B_{4r}$, we have \(|z'|\le4r\) and \(|w'|\le4r\), thus
\[
|z'|^{d+1}\le4r|z'|^d,\qquad
 |z'|\,|w'|\le4r|w'|,\qquad
 |w'|^2\le4r|w'|.
\]
Combining this with \(|z'|^d+|w'|\le C(|z|^d+|w|+\lambda_j^d)\), the remainder is bounded by
\[
Cr\bigl(|z|^d+|w|+\lambda_j^d\bigr).
\]
We take \(r\) sufficiently small such that \(Cr<\varepsilon\).

By substituting the above estimates into (\ref{eq:taylor}), and noting that \(\varepsilon\) can be chosen arbitrarily small, we obtain
\begin{equation}\label{eq:bound of rho}
\Real w+P(z)\le \varepsilon_1R(x)^d+C_{\varepsilon_1}\lambda_j^d.
\end{equation}
 Now note that \(y_z=z\), \(\Real w=\Real y_w+A_0\lambda_j^d\), and
\[
R(x)^d=|z|^d+|w|
\le |z|^d+|w-A_0\lambda_j^d|+A_0\lambda_j^d
=R(y)^d+A_0\lambda_j^d.
\]
After substituting into (\ref{eq:bound of rho}), we then get
\[
\begin{aligned}
\Real y_w+P(y_z)
&\le\varepsilon_1R(x)^d+\bigl(C_{\varepsilon_1}-A_0\bigr)\lambda_j^d\\
&\le\varepsilon_1R(y)^d
+\bigl[C_{\varepsilon_1}+(\varepsilon_1-1)A_0\bigr]\lambda_j^d.
\end{aligned}
\]
Choose \(A_0\) large enough such that
\[
(1-\varepsilon_1)A_0>C_{\varepsilon_1}+1,
\]
then
\[
\Real y_w+P(y_z)\le\varepsilon_1R(y)^d-\lambda_j^d.
\]
 In particular, if $y=0$, then the above estimate implies $0\leq-\lambda_j^d$ which is impossible. Therefore, for \(x\in W_j\cap B_{3r}\), we know that $y\neq0$. By taking \(\varepsilon_1\) smaller than the cone constant in Proposition \ref{prop:sector}, we conclude that for \(x\in W_j\cap B_{3r}\) we must have \(y\ne0\) and \(y\in\mathcal K\). This completes the proof.
\end{proof}

\begin{proof}[Proof of Proposition \ref{prop:one}]
    
  For $x$ with \(r/2<|x|<5r/2\), we have
\[
R(x)^d=|z|^d+|w|\ge m_r>0.
\]
By the outer neighborhood condition and (\ref{eq:jets}), we choose \(V_j\) such that the assertion \(\rho_j<\varepsilon_0m_r/8\) holds on \(V_j\cap B_{3r}\). We put \(m_r = \min R(x)^d > 0\) on the fixed annulus \(r/2 \le |x| \le 5r/2\). By (\ref{eq:jets}) and convergence of the coefficients, we then get
\[
|\rho_j(x) - \operatorname{Re} w - P(z)| \le C r R(x)^d + o_j(1).
\]
Take \(r\) small and then \(j\) large such that the right-hand side is at most \(\varepsilon_0 R(x)^d/4\). We now take the larger outer domain \(V_j\) from Lemma \ref{lem:solution} such that \(\rho_j < \varepsilon_0 m_r/8\) on \(V_j \cap B_{3r}\). Set \(y = x - c_j\) on \(V_j\cap\{r/2<|x|<5r/2\}\), then  we have \(|c_j| \le m_r/2\) for large \(j\), thus
\[
R(y)^d \ge R(x)^d/2, \qquad \operatorname{Re} y_w + P(y_z) \le (3\varepsilon_0/8)R(x)^d < \varepsilon_0 R(y)^d,
\]
and \(y\) belongs to a fixed compact subset of \(\mathcal K \subset\mathcal E\). Hence
\begin{equation*}
G_j(x)=c_j+T_{\lambda_j,a}(x-c_j)
\end{equation*}
is holomorphic on these regions. By Lemma \ref{lem:translate}, it is also holomorphic on \(W_j\cap B_{3r}\).
Let \(\chi\) be a smooth cutoff  satisfying
\begin{equation*}
0\le\chi\le1,\qquad \chi\equiv1\text{ on }B_r,\qquad \chi\equiv0\text{ outside }B_{2r}.
\end{equation*}
We then define the \((0,1)\)-form
\begin{equation*}
\alpha_j=(G_j-\id)\bar\partial\chi
\end{equation*}
on $V_j$. Since the support of \(\bar\partial\chi\) lies in the annulus \(r\le|x|\le2r\),  \(G_j\) is holomorphic there. Moreover,
\[
\bar\partial\alpha_j
=\bar\partial(G_j-\id)\wedge\bar\partial\chi
+(G_j-\id)\,\bar\partial^2\chi=0,
\]
thus \(\alpha_j\) is a smooth \(\bar\partial\)-closed form. Set $y=x-c_j$. Combining \(G_j-\id=T_{\lambda_j,a}(y)-y\) with Lemma \ref{lem:separation}, then \(||\alpha_j||_{C^1}\le Ca\). By applying Lemma \ref{lem:solution} to the components of \(\alpha_j\), we obtain a solution \(u_j\) satisfying
\begin{equation*}
\bar\partial u_j=\alpha_j,\qquad
\ord_0u_j\ge d+1,
\end{equation*}
as well as the interior estimates (\ref{eq:upper bound of uj}) and (\ref{eq:upper bound of gradient}).
Since $W_j\subset U_{4\lambda_j}\subset V_j$ for large $j$, we then  define the function
\begin{equation}\label{eq:holo inj}
F_j(x)=x+\chi(x)\bigl(G_j(x)-x\bigr)-u_j(x)
\end{equation}
on \(W_j\)
with the convention that the product is zero outside \(B_{2r}\). We now verify that \(F_j\) is holomorphic. Note that
\begin{equation*}
\begin{aligned}
\bar\partial F_j
&=\bar\partial\chi\wedge(G_j-\id)
+\chi\,\bar\partial(G_j-\id)-\bar\partial u_j\\
&=(G_j-\id)\bar\partial\chi-\alpha_j=0.
\end{aligned}
\end{equation*}
Here \(\bar\partial(G_j-\id)=0\) because \(G_j\) is holomorphic on $W_j\cap B_{3r}$, which contains the support of $\chi$ relative to $W_j$ 
while  \(\chi=0\) and \(\alpha_j=0\) outside \(B_{2r}\), thus \(\bar\partial u_j=0\) and \(F_j=x-u_j\) is also holomorphic. Therefore, \(F_j\) is holomorphic on all of \(W_j\).
For $x$ inside \(B_{2r}\) with \(\chi\ne0\), by the displacement estimate in Lemma \ref{lem:separation}, we have \(|G_j(x)-x|\le C_La\), and \(F_j(x)-x=-u_j(x)\) outside \(B_{2r}\). Since \(W_j\subset U_{\delta_1}(\Omega_j)\), (\ref{eq:upper bound of uj}) then implies \(|u_j|\le Ca\). Combining these, we obtain
\begin{equation}\label{eq:estimate of f}
\sup_{W_j}|F_j-\id|\le Ca.
\end{equation}
Finally, we compute the limit of \(F_j\circ L_j\) on \(B_3\). Let \(X\in B_3\) and set \(x=L_jX=\delta_{\lambda_j}X\). For large \(j\), we have \(x\in B_r\), and hence \(\chi(x)=1\). Put
\[
Y=X-(0,A_0).
\]
Since \(c_j=\delta_{\lambda_j}(0,A_0)\), then
\[
x-c_j=\delta_{\lambda_j}Y.
\]
From Lemma \ref{lem:translate}, we get
\[
\Real Y_w+P(Y_z)\le\varepsilon_1R(Y)^d-1,
\]
thus \(Y\in\mathcal K\) . Since $T_{\lambda,a}(\delta_{\lambda }y)\to S_a(y)$ as $\lambda\to0$, 
\[
T_{\lambda_j,a}(x-c_j)
=T_{\lambda_j,a}(\delta_{\lambda_j}Y)
=\delta_{\lambda_j+a/(1+H(Y))}Y
\longrightarrow S_a(Y).
\]
Therefore, \(c_j\to0\). For \(u_j\), because \(|Du_j(z)|\le Ca|z|^d\) and \(u_j(0)=0\), after integrating along the segment \([0,L_jX]\), we then get
\begin{equation*}
\sup_{X\in B_3}|u_j(L_jX)|
\le Ca\sup_{X\in B_3}|L_jX|^{d+1}
=O\left(a\lambda_j^{d+1}\right)\to0.
\end{equation*}
Therefore,
\begin{equation*}
\Psi_j(X):=F_j(L_jX)\longrightarrow \Psi(X):=S_a(Y)
\end{equation*}
converges uniformly on \(B_3\). By Lemma \ref{lem:scalar}, \(S_a\) is injective, thus the limit map \(\Psi\) is injective. 

It remains to prove that \(F_j\) is injective on all of \(W_j\). Fix \(\delta<\min(r,\delta_1)/2\), where \(\delta_1\) comes from the interior estimate (\ref{eq:upper bound of uj}). For \(x_1,x_2\in W_j\), there are three cases:

\noindent
\textbf{Case 1: If \(x_1,x_2\in B_\delta\) with $x_1\neq x_2$.} Let \(y_i=x_i-c_j\), \(Y_i=T_{\lambda_j,a}(y_i)\) and \(s=\max_iR(Y_i)\). By Lemma \ref{lem:translate}, \(y_i\in\mathcal K\). By (\ref{eq:diff of r}), we know that $s\leq\max_iR(y_i)+Ca$.  After taking \(\delta\) sufficiently small and $j$ sufficiently large such that $\max_i R(y_i)<1/2$ and require $Ca<1/2$, we then get \(s<1\). From Lemma \ref{lem:separation},
\begin{equation*}
|G_j(x_1)-G_j(x_2)|
=|Y_1-Y_2|
\ge c\,s^{d-1}|x_1-x_2|.
\end{equation*}
By (\ref{eq:translate}), then $\lambda_j^d\leq\epsilon_1 R(y_i)^d-\operatorname{Re}(y_i)_w-P((y_i)_z)\leq CR(y_i)^d$. Therefore, we get 
$\lambda_j\leq CR(y_i)$. Combining (\ref{eq: dif of h}) with $R(T_{\lambda_j,a}y)\geq R(y)$, then $R(y_i)\leq s$ and $|c_j|=A_0\lambda_j^d\leq Cs^d$. For $s\leq1$ we have $|y_i|\leq R(y_i)+R(y_i)^d\leq 2s$ and $|x_i|\leq Cs$. By \(|Du_j(x)|\le Ca|x|^d\) in (\ref{eq:upper bound of gradient}), then \(|Du_j|\le Ca s^d\) on the segment $L$ joining $x_1$ and $x_2$. After making an integration along $L$, we obtain
\[
|u_j(x_1)-u_j(x_2)|\le Ca s^d|x_1-x_2|
=s^{d-1}(Ca s)|x_1-x_2|.
\]
Since \(\chi\equiv1\) on \(B_\delta\), \(F_j(x_i)=G_j(x_i)-u_j(x_i)\), and hence
\begin{equation*}
|F_j(x_1)-F_j(x_2)|
\ge (c-Cas)s^{d-1}|x_1-x_2|.
\end{equation*}
Choose \(a\) small enough such that \(Cas<c/2\) for \(s<1\), then the parenthesis is positive, hence \(F_j(x_1)\ne F_j(x_2)\).

\noindent
\textbf{Case 2: At least one endpoint is outside \(B_\delta\) and \(|x_1-x_2|<\ell\).} We take
\[
\ell<\min\left\{\frac{\delta}{2},\frac{\delta_1}{2},\frac{r}{4}\right\}.
\]
The segment $L$ joining \(x_1,x_2\) avoids \(B_{\delta/2}\). Since \(W_j\subset U_{4\lambda_j}(\Omega_j)\) and \(4\lambda_j+\ell<\delta_1\) for sufficiently large \(j\), $L$ lies in \(U_{\delta_1}(\Omega_j)\). If $L$ intersects \(B_{2r}\), then one endpoint lies in \(B_{3r}\), and its translate \(x-c_j\) lies in a fixed compact subset of \(\mathcal E\) from Lemma \ref{lem:translate}. By shrinking \(\ell\), we may assume the translated segment within a neighborhood of this compact set. In that neighborhood, the expression (\ref{eq:holo inj}) is smooth, and its derivative along the segment is
\[
I+O(a),
\]
because \(DG_j=I+O(a)\) on the corresponding compact set and if the segment avoids \(B_{2r}\), use directly \(F_j=\id-u_j\) and \(Du_j=O(a)\). Integration along the segment also implies
\begin{equation*}
|F_j(x_1)-F_j(x_2)|\ge(1-Ca)|x_1-x_2|>0
\end{equation*}
provided \(a\) is sufficiently small.

\noindent
\textbf{Case 3: If \(|x_1-x_2|\ge\ell\).} By the displacement estimate (\ref{eq:estimate of f}), then
\[
|F_j(x_1)-F_j(x_2)|
\ge|x_1-x_2|-2Ca
\ge\ell-2Ca>0
\]
provided \(a<\ell/(4C)\). Here \(a\) is chosen last and can be made arbitrarily small independently of \(j\), and the proof is completed.
\end{proof}

\begin{proof}[Proof of Proposition~\ref{prop:induction}]
We use induction on the even integer \(d\). Fix \(\eps>0\) and any sequence \((\Omega_j,x_j)\) satisfying
Section~\ref{sec:classes} at degree \(d\).
We then scale as in Section~\ref{sec:scale} and pass to a subsequence on
which \(b_j\to b\) and the rescaled coefficients converge. If \(b>0\) in
Section~\ref{sec:scale}, it is enough to take \(K'_j=\id\) on \(\Omega'_j\).
This covers the base case \(d=2\), where \(b_j=1\).
If \(b=0\), by Section~\ref{sec:scale}, the sequence \((\Omega'_j,x'_j)\)
satisfies (\ref{eq:jets}) with an even degree \(d'<d\)
and \(x'_j=(0,-b_j)\to0\). By
Proposition~\ref{prop:outer} and \eqref{eq:newtube}, the scaled sequence satisfies the
outer neighborhood condition \eqref{eq:tube}. Therefore,
we can apply induction assertion at degree \(d'\) with
tolerance \(1/2\). 

After passing to a subsequence,
there exists \(r'>0\) such that
\[
 \sup_{\Omega'_j}|{K'_j-\id}|<1/2,\qquad
 B_{r'}(v_j)\subset K'_j(\Omega'_j),\qquad v_j=K'_j(x'_j).
\]
Therefore, we have \(L_jK'_j(\Omega'_j)\subset W_j\). Since $K'_j(\Omega_j')\subset U_{1/2}(\Omega_j')\subset U_4(\Omega_j')$, the composition
\begin{equation}\label{eq:composition}
 K_j=F_j\circ L_j\circ K'_j\circ L_j^{-1},\qquad
 \sup_{\Omega_j}|{K_j-\id}|\le Ca+\lambda_j/2
\end{equation}
is well defined and injective, and the two terms in the displacement
bound come from \(F_j-\id\) and the norm of \(L_j\) times the
displacement of \(K'_j\), respectively. Fix \(a\) small enough such that $F_j$ is injective on $W_j$ and \(Ca<\eps/2\), then take large \(j\).

Since $x_j'=(0,-b_j)$ with $0<b_j\leq1$, then we have \(|{v_j}|\le3/2\). Fix \(0<h<\min(r',1/2)\).
By compactness and injectivity,
\[
 m=\min_{\substack{|{v}|\le3/2\\ |{X-v}|=h}}
             |{\Psi(X)-\Psi(v)}|>0 .
\]
Since $\Psi_j\to\Psi$ uniformly on $B_3$, then there exists $J_0>0$ such that 
\begin{equation}\label{eq:lower bound of psi}
|\Psi_j(X)-\Psi_j(v)|\geq m/2
\end{equation}
holds when $j\geq J_0$, $|v|\leq3/2$ and $|X-v|=h$. For fixed $j\geq J_0$, let $U_j=\Psi_j(B_h(v_j))$, then $U_j$ is open by
invariance of domain. Moreover, $\partial(\Psi_j(B_h(v_j)))\subset\Psi_j(\partial B_h(v_j))$. From (\ref{eq:lower bound of psi}), every point on \(\partial U_j\) has distance at least \(m/2\) from the center \(\Psi_j(v_j)\). Now take any \(z\in B_{m/2}(\Psi_j(v_j))\). If \(z\notin U_j\), then the line segment from the center \(\Psi_j(v_j)\in U_j\) to \(z\) must intersect \(\partial U_j\) at the first point where it leaves \(U_j\), but the distance from this intersection point to the center is less than \(m/2\), which is a contradiction. Therefore,
\begin{equation*}
B_{m/2}\bigl(\Psi_j(v_j)\bigr)\subset U_j.
\end{equation*}
Note that $h<r'$, then \(\overline{B_h(v_j)}\subset K'_j(\Omega'_j)\). Hence
\begin{equation*}
U_j=\Psi_j\bigl(B_h(v_j)\bigr)
\subset\Psi_j\bigl(K'_j(\Omega'_j)\bigr)
=F_j\bigl(L_jK'_j(\Omega'_j)\bigr)
\subset K_j(\Omega_j),
\end{equation*}
where the last step follows from \(K_j=F_j\circ L_j\circ K'_j\circ L_j^{-1}\). Moreover,
\begin{equation*}
\Psi_j(v_j)
=F_j\bigl(L_jK'_j(x'_j)\bigr)
=F_j\bigl(L_jK'_j(L_j^{-1}x_j)\bigr)
=K_j(x_j),
\end{equation*}
we then obtain
\begin{equation*}
B_{m/2}\bigl(K_j(x_j)\bigr)\subset K_j(\Omega_j).
\end{equation*}
Here \(m>0\) depends only on the chosen subsequence and the fixed \(a\), and not on \(j\). Set
\[
r_*=\frac m2.
\]
This yields the inner ball condition in Proposition \ref{prop:induction}.
\end{proof}

We now specialize Proposition~\ref{prop:induction} to a sequence
constructed from the fixed domain \(D\) of Theorem~\ref{thm:main}.
We use \(D_j\) for these particular domains and \(\xi_j\) for their
marked points. We first verify the common hypotheses (\ref{eq:jets}) and the outer neighborhood condition before
applying the proposition.

\begin{proof}[Proof of Theorem~\ref{thm:main}]
Suppose that the conclusion of Theorem~\ref{thm:main} fails, then there exists $q_j\in D$ such that $s_D(q_j)\to0$. After passing to a subsequence, we assume that $q_j\to p\in\partial D$, which is of type $\Delta_1(p)$. We choose an integer $N>\Delta_1(p)$.

Let \(p_j\) be the closest boundary point to \(q_j\), which is unique in a
tubular neighborhood of the smooth compact boundary. We translate \(p_j\)
to zero and rotate the outward unit normal to the positive real
\(w\)-axis. By using signed distance as the defining function near the
boundary, the linear term is \(\Real w\) and \(q_j\) becomes
\((0,-t_j)\) with \(t_j=|{q_j-p_j}|\).

For \(\ell=2,\ldots,N\), by a similar construction in \cite[Proposition 1.1]{Catlin2}, we can make a shear
\(w\mapsto w+c_{\ell,j}z^\ell\) to cancel the pure part of degree
\(\ell\) in the restriction to \(w=0\), where $c_{\ell,j}$  depends smoothly on $p_j$.  Therefore, the resulting polynomial
automorphisms \(A_j\) and their inverses converge on compact sets,
with all derivatives, to inverse automorphisms. Let $\rho_{\infty}$ denote the limiting normalized defining function, and let $d$ be the smallest degree of a nonzero homogeneous term in $\rho_{\infty}(z,0)$. Such a degree exists with $d\leq N$. Otherwise, the regular holomorphic curve $z\to A_{\infty}^{-1}(z,0)$ would have order of contact at least $N+1$ with $\partial D$ at $p$, contradicting the choice of $N$. Since the pure terms have been removed through order $N$, thus the degree-$d$ term $P$ is nonzero and has no pure terms. Moreover, smooth convergence implies $P_{\ell,j}\to0$ for $\ell<d$ and $P_{d,j}\to P$.  We now set 
\[
D_j=A_j(D),\qquad \xi_j=A_j(q_j)=(0,-t_j).
\]

After considering $\lambda^{-d}\rho_{\infty}(\lambda z,\lambda^dw)$ as $\lambda\to0$, we then get the limit
\(\Real w+P(z)\). Since the Levi nonnegativity passes to this limit as explained
in Section~\ref{sec:scale}, then \(\Delta P\ge0\). Moreover, because \(P\) is
nonzero and mixed, we know that \(\Delta P\not\equiv0\). Note that the data \(D_j=A_j(D)\) satisfy \eqref{eq:jets}.

We now show that the sequence $\{D_j\}$ satisfies the outer neighborhood condition. Note that  the Finite type assumption of $D$ implies that $D$ satisfies Catlin's property (P) \cite{Catlin,Haslinger}. By Sibony's theorem, as discussed in \cite{Harrington}, \(\overline D\) admits a Stein neighborhood basis. Fix \(\eta>0\).
we choose a bounded pseudoconvex open neighborhood \(V\) of \(\overline D\)
in a sufficiently small metric neighborhood of \(\overline D\), and set
\[
                \ V_j=A_j(V).
\]
On a small fixed ball, the pulled-back signed distance \(\rho_j\)
is then less than \(\eta\) on \(V_j\). The sets \(V_j\) are uniformly
bounded by compact convergence of \(A_j\).

To see the common thickness explicitly, put
\(\delta_0=\dist(\overline D,\C^2\setminus V)>0\).
Let \(C\ge1\) bound \(|{DA_j^{-1}}|\) on a ball containing
\(U_1(D_j)\) for all sufficiently large \(j\), and  set
\(\nu=\min(1/2,\delta_0/(2C))\).
If \(x\in U_\nu(D_j)\), choose \(y\in D_j\) such that
\(|{x-y}|<\nu\). After integrating $DA_j^{-1}$ on the segment $[x,y]$, then
\[
    |{A_j^{-1}(x)-A_j^{-1}(y)}|
          \le C|{x-y}|<\delta_0 .
\]
Since \(A_j^{-1}(y)\in D\), we have \(x\in V_j\). This proves the outer neighborhood condition assertion.

Since $A_j\to A_{\infty}$ uniformly on $\overline{D}$, we then choose \(M\) such that \(A_j(D)\subset B_M\). By Proposition \ref{prop:induction}, after passing to a subsequence, there exists an embedding $K_j:D_j\to\C^2$ and $r_*>0$ such that
\[
\sup_{x\in D_j}|K_j(x)-x|\leq1\qquad B_{r*}(K_j(\xi_j))\subset K_j(D_j).
\]
Let $f_j(z)=\frac{K_j\circ A_j(z)-K_j(\xi_j)}{2(M+1)+1}$, then $f_j$ embeds \(D\) in \(\B\) and
$B_{r_*/(2(M+1)+1)}\subset f_j(D)\subset\B.$
Therefore,
\[
 s_D(q_j)\ge\frac{r_*}{2(M+1)+1}>0
\]
along the subsequence, contradicting the choice of \(q_j\).
\end{proof}

\noindent\textbf{AI Disclosure.}
During the preparation and revision of this manuscript, the authors used OpenAI's ChatGPT for language editing and to improve the clarity of the mathematical exposition. The authors have manually reviewed and edited all AI-generated content and take full responsibility for the accuracy, completeness, and originality of the entire manuscript.



\bibliographystyle{plain}
\bibliography{ref}
\end{document}